\documentclass[11pt]{amsart}
\usepackage[T1]{fontenc}
\usepackage{lmodern,amssymb,mathtools,booktabs,microtype,needspace}
\usepackage[margin=1in]{geometry}
\usepackage{iftex}
\usepackage{hyperref}

\ifPDFTeX
\fi
\newtheorem{theorem}{Theorem}[section]
\newtheorem{lemma}[theorem]{Lemma}
\newtheorem{proposition}[theorem]{Proposition}

\title[Integral groups of symmetric products]{Integral homology and Chow groups \\
for symmetric products of complex projective space}

\author[Y. Chen]{Youming Chen}
\address{School of Mathematical Science, Chongqing University of Technology,
Chongqing 400054, P.R. China}
\email{youmingchen@cqut.edu.cn}

\author[W. Hu]{Wenchuan Hu}
\address{School of Mathematics, Sichuan University, Chengdu 610064, P.R. China}
\email{huwenchuan@gmail.com}

\author[Y. Xie]{Yu Xie}
\address{School of Mathematics, Sichuan University, Chengdu 610064, P.R. China}
\email{xieyu02@stu.scu.edu.cn}

\date{\today}

\begin{document}
\begin{abstract}
We determine the elementary divisors of the integral homology
and Chow groups of the symmetric products of complex projective space.
We also compute the cokernel of the integral cycle class map in every dimension.
The homological calculation uses the weighted decomposition of Dold and Milgram.
On the Chow side, a motivic decomposition reduces the problem to symmetric products of affine space.
Closures of strata defined by coordinate equalities generate their Chow groups,
and two successive bar constructions determine the orders of the generators.
We give sharp bounds for the first occurrence of each prime power in the cokernel.
For every projective dimension at least two, the first failure of surjectivity occurs in cycle dimension ten and symmetric degree six.
We also give formulas in low codimension and integral presentations in terms of fundamental cycles.
\end{abstract}
\maketitle

\section{Introduction}
Let \(n,d\geq0\). For a complex quasiprojective variety \(V\),
write \(\operatorname{SP}^d(V)=V^d/\mathfrak{S}_d\) for its \(d\)-th symmetric product,
the coarse quotient by the symmetric group,
with \(\operatorname{SP}^0(V)=\operatorname{Spec}(\mathbb{C})\).
We work over \(\mathbb{C}\) and set \(X_{n,d}=\operatorname{SP}^d(\mathbb{P}^n)\).
The group \(\operatorname{CH}_q(V)\) consists of algebraic cycles of dimension \(q\) modulo rational equivalence,
with integral coefficients.
We use integral singular homology of the complex points unless coefficients are specified.
For \(q\geq0\),
let
\[
 D_q(n,d)=\operatorname{coker}\bigl(
 \operatorname{CH}_q(X_{n,d})\xrightarrow{\operatorname{cl}}
 H_{2q}(X_{n,d};\mathbb{Z})\bigr),
\]
where \(\operatorname{cl}\) is the cycle class map.
This map is split injective and has finite cokernel \cite[Theorem~1.1]{ch}.
And  a summand of order two in codimension two for \(n\geq3\) and \(d\geq6\) was exhibited in \cite[Theorem~1.2]{ch}.
In this paper, we determine the elementary divisors of both groups and of the cokernel,
counting cyclic summands of each exact prime-power order in the primary decomposition.

Throughout, the parameters \(n,d,k,q\) are nonnegative integers.
The letter \(p\) denotes a prime, \(v_p(m)\) is the \(p\)-adic valuation of a positive integer \(m\),
and square brackets preceding a series denote coefficient extraction.
In the series below, \(x\) records homological degree, \(u\) records cycle dimension,
and \(z\) records symmetric degree, also called weight.

\begin{theorem}
\label{thm:intro-groups}
Let \(R_n^H(x,z)=\prod_{i=0}^{n}(1-zx^{2i})^{-1}\) and
\(\rho_k=[x^kz^d]R_n^H(x,z)\). Then
\[
\begin{aligned}
 H_k(X_{n,d};\mathbb{Z})
   &\simeq\mathbb{Z}^{\rho_k}\oplus
       \bigoplus_{p^e\leq d}(\mathbb{Z}/p^e)^{\mu_{p,e}(n,d,k)},\\
 \operatorname{CH}_q(X_{n,d})
   &\simeq\mathbb{Z}^{\rho_{2q}}\oplus
       \bigoplus_{p^e\leq d}(\mathbb{Z}/p^e)^{a_{p,e}(n,d,q)},\\
 D_q(n,d)&\simeq
       \bigoplus_{p^e\leq d}(\mathbb{Z}/p^e)^{
          \mu_{p,e}(n,d,2q)-a_{p,e}(n,d,q)} .
\end{aligned}
\]
Here the sums run over primes \(p\) and integers \(e\geq1\).
The homology multiplicity \(\mu_{p,e}\) is the coefficient in \eqref{eq:hom-exact},
while the Chow multiplicity \(a_{p,e}\) is the coefficient in \eqref{eq:chow-exact}.
Proposition~\ref{prop:positive} gives a direct count of the cokernel multiplicities.
\end{theorem}

\begin{theorem}
\label{thm:intro-onsets}
Assume that \(n\geq2\). For a prime \(p\) and an integer \(e\geq1\), write \(t=p^{e-1}\).
In integral singular homology, a summand \(\mathbb{Z}/p^e\) occurs precisely
when \(d\geq p^e\), with first degree \(2(p+1)t\).
In the Chow group, the same threshold has first cycle dimension \((p+1)t\).
In both theories, the summand of this order at the first degree has multiplicity one.
The torsion in each theory has exponent \(\operatorname{lcm}(1,\ldots,d)\),
interpreted as \(1\) for \(d=0\).

All odd degree singular homology groups below degree \(13\) vanish,
and all odd degree groups vanish when \(d\leq3\).
For \(d\geq4\), one has \(H_{13}(X_{n,d};\mathbb{Z})=\mathbb{Z}/2\).

For the cokernel, the following table gives the first possible symmetric degree \(d_0\)
for a summand of exact order \(p^e\) and the first cycle dimension \(q_0\) for every \(d\geq d_0\).
Here \(s_n(p)=4p+4\) for \(n=3\) and \(s_n(p)=3p+6\) for \(n\geq4\).
\[
\begin{array}{c|c|c}
\text{range}&d_0&q_0\\ \hline
n=2,\ e=1&p+p^2&p^2+2p+2\\
n=2,\ e\geq2&t(p+p^2+p^3)&t(p+p^2+p^3+3)+1\\
n\geq3,\ e=1&3p&\min\{s_n(p)+1,\ p^2+2p+2\}\\
n\geq3,\ e\geq2&3p^e&ts_n(p)+1
\end{array}
\]
In particular, the cycle class map is an isomorphism for \(q\leq9\) or \(d\leq5\),
and \(D_{10}(n,d)=\mathbb{Z}/2\) exactly when \(n\geq2\) and \(d\geq6\).
\end{theorem}

\begin{theorem}
\label{thm:intro-low}
For \(n,d\geq2\), \(\operatorname{CH}_{nd-1}(X_{n,d}) \simeq\mathbb{Z}\oplus\mathbb{Z}/2\),
and the cycle class map is an isomorphism there.
In codimension two, the free rank is two,
and the Chow torsion is given by the following table.
\[
\begin{array}{c|c|c}
 &n=2&n\geq3\\ \hline
d=2 &0&\mathbb{Z}/2\\
d=3 &\mathbb{Z}/6&\mathbb{Z}/6\oplus\mathbb{Z}/2\\
d\geq4 &\mathbb{Z}/12\oplus\mathbb{Z}/2&
          \mathbb{Z}/12\oplus(\mathbb{Z}/2)^2
\end{array}
\]
The codimension two cokernel is zero for \(d\leq5\) and is \(\mathbb{Z}/2\) for \(d\geq6\).
For all \(n,d,q\geq0\), addition of a fixed point induces isomorphisms on \(\operatorname{CH}_q\), \(H_{2q}\),
and \(D_q\) whenever \(d\geq q\).
For \(n\leq1\), all cycle class maps are isomorphisms and all integral homology groups are torsion free.
\end{theorem}

For symmetric degrees through five, Theorem~\ref{thm:small-chow}
gives finite polynomial expressions for all multiplicities.
The homological multiplicities follow from Dold's additive invariance
and Milgram's weighted calculation for spheres \cite{dold,mil}.
On the algebraic side,
we identify the summands in a motivic decomposition with products of affine symmetric powers.
On each product we construct generators for the Chow groups and follow their fundamental classes
through two successive bar constructions.

\begin{theorem}
\label{thm:intro-presentation}
For every \(n,d,q\geq0\), there is an effectively constructible finite triangulation of \(X_{n,d}(\mathbb{C})\)
and a finite family of algebraic \(q\)-cycles supported on its subcomplexes with the following property.
Let \(K\) and \(B\) be the lattices of integral \(2q\)-cycles and boundaries, respectively,
and let \(\Lambda\) be the sum of \(B\) and the lattice generated by the fundamental chains of the chosen cycles.
Then
\[
 \operatorname{CH}_q(X_{n,d})\cong\Lambda/B,\quad
 D_q(n,d)\cong K/\Lambda .
\]
\end{theorem}

This paper is organized as follows.
Section~\ref{sec:integral-homology} computes integral homology.
Section~\ref{sec:double-bar} identifies the Chow summands, and
Section~\ref{sec:main-defect} determines which elementary divisors
survive in the cokernel. Sections~\ref{sec:examples}
and~\ref{sec:configuration} give explicit groups and applications to
configuration spaces. Section~\ref{sec:effective} proves
Theorem~\ref{thm:intro-presentation} and describes an independent
cellular calculation.

\section{Integral homology}\label{sec:integral-homology}
In this section, the exponent of \(x\) records the real homological degree, and that of \(z\) records the symmetric weight.
The series \(R_n^H\) incorporates both the free divided power factors and the weight of the distinguished point.
Fix a prime \(p\). For each \(1\leq i\leq n\),
the factors are indexed by pairs consisting of an ordered composition \(t_1+\cdots+t_l=2i\) into \(l\geq2\) positive parts with \(t_1\) even,
together with a tuple \((s_1,\ldots,s_{l-1})\) of positive integers.
For such a pair, define
\[
 S_j=\sum_{a=j}^{l-1}s_a,\quad B=p^{S_1},\quad
 A=t_l+\sum_{j=1}^{l-1}(t_j+(t_j\bmod 2))p^{S_j}.
\]
The corresponding factor is \(P_p(A,B)\) when \(t_l\) is even and \(E_p(A,B)\) when \(t_l\) is odd.
Distinct pairs of compositions and tuples index distinct factors, even when the bidegrees \((A,B)\) coincide.
These are the indices assigned by Milgram to the even spheres \cite[Theorem~4.2(i)]{mil}.

Apart from its unit, a \(P\)-factor carries a cyclic summand of order \(p^{1+v_p(k)}\) in bidegree \((kA,kB)\) for every \(k\geq1\),
while an \(E\)-factor has one of order \(p\) in bidegree \((k(A+1)-1,kB)\) for every \(k\geq1\).
For \(e\geq1\), the series for positive choices in one factor whose order is at least \(p^e\) is therefore
\[
 g_{f,e}(x,z)=
 \begin{cases}
 (x^Az^B)^{p^{e-1}}/(1-(x^Az^B)^{p^{e-1}}),& f=P_p(A,B),\\
 x^Az^B/(1-x^{A+1}z^B),& f=E_p(A,B),\ e=1,\\
 0,& f=E_p(A,B),\ e>1 .
 \end{cases}
\]
For the given \(n\), set \(Q_{p,e}(x,z)=\prod_f(1+(1+x)g_{f,e}(x,z))\),
the product running over all factors.
The multiplicity of \(\mathbb{Z}/p^e\) in \(H_k(X_{n,d};\mathbb{Z})\) is
\begin{equation}\label{eq:hom-exact}
 \mu_{p,e}(n,d,k)=[x^kz^d]\,
 R_n^H(x,z)\frac{Q_{p,e}(x,z)-Q_{p,e+1}(x,z)}{1+x}.
\end{equation}
Each positive term has weight at least \(B\), so only factors with \(B\leq d\) contribute in symmetric degree \(d\).

\subsection{The classical weighted model}
Let \(Y_n=\bigvee_{i=1}^n S^{2i}\), with \(Y_0\) a point.
The integral homology of \(Y_n\) agrees with that of  \(\mathbb{P}^n_{\mathbb{C}}\) in each degree,
so Dold's theorem furnishes additive isomorphisms
\[
 H_k(X_{n,d};\mathbb{Z})\simeq H_k(\operatorname{SP}^d(Y_n);\mathbb{Z})
\]
for all \(k,d\) \cite[Theorem~7.2]{dold}.
For a connected based CW complex \(Y\), Steenrod's splitting expresses the reduced homology of
\(\operatorname{SP}^d(Y)\) as the direct sum of the weight-\(w\) groups
\[
 H_k(\operatorname{SP}^w(Y),\operatorname{SP}^{w-1}(Y);\mathbb{Z}),
 \quad 1\leq w\leq d
\]
\cite[(9.3) and (10.3)]{dold}.
In these pairs the inclusion adjoins the chosen base point.
Applied to \(Y_n\), this reduces the problem to these graded abelian groups.

Milgram computes the relative weight groups of \(Y_n\)
by a tensor product of bigraded differential algebras \cite[Theorem~4.2(i) and~5.1]{mil}.
For each \(S^{2i}\), the free divided power factor has a basis element of degree \(2ij\) and weight \(j\) for all \(j\geq0\).
The other factors are the indexed \(P_p(A,B)\) and \(E_p(A,B)\) of Section~\ref{sec:integral-homology},
together with the unit in degree and weight zero.
Milgram's order for the \(j\)-th positive
polynomial term is \(p\) times the largest power of \(p\) dividing \(j\),
which yields the order \(p^{1+v_p(j)}\) used above \cite[Definition~2.2--2.3 and the following paragraph]{mil}.

In each weight, the factor complexes are free over \(\mathbb{Z}\).
Choosing bases of the boundary groups,
splitting off their lifts from the chain groups,
and applying Smith normal form to the inclusions of the boundaries in the cycles,
we may write each factor as a sum of one-term free homology groups,
of two-term resolutions of cyclic torsion groups, and of contractible complexes.
The Koszul calculation of the next subsection applies to the tensor product of these pieces
and yields the elementary divisors.
Passing to a finite stage amounts to summing over the weights \(w\leq d\),
which accounts for the factor \((1-z)^{-1}\) in \(R_n^H\).
In the coefficient of a fixed monomial only factors with \(B\leq d\) occur, so that, for \(d\geq1\),
the sum of the gaps in the indexing composition is bounded by \(\lfloor\log_p d\rfloor\).
A term of order at least \(p^e\) arising from a \(P\)-factor has weight at least \(p^{e-1}B\geq p^e\),
whereas an \(E\)-factor can contribute only when \(e = 1\), and then \(B\geq p\).
Finally, the free rank vanishes in odd degrees and, in degree \(2q\),
equals, by \cite[Proposition~3.4]{ch}, the number of partitions of \(q\) into at most \(d\) parts, each of size at most \(n\).

\subsection{Tensor products and the coefficient formula}
Select \(m\geq1\) distinct factors and one cyclic summand of positive weight.
If the chosen orders are \(p^{a_1},\ldots,p^{a_m}\),
the tensor product of the corresponding two-term free resolutions is the shifted Koszul complex on \(p^{a_1},\ldots,p^{a_m}\).
A unimodular change of basis reduces the list to \((p^{\min_j a_j},0,\ldots,0)\).
Relative to the sum of the bottom degrees,
a shift  \(v\) therefore contributes \(\binom{m-1}{v}\) copies of that order for \(0\leq v\leq m-1\),
while the weight stays unchanged.
Selecting positive terms at two distinct primes gives an acyclic tensor product.
The shift polynomial is \((1+x)^{m-1}\), which accounts for the division by \(1+x\) once the empty selection cancels.
The free divided powers and the base point contribute \(R_n^H\).
Comparing consecutive order thresholds now proves the formula.
To compute \(H_{2q}\) one keeps the full degrees produced by these tensor products and extracts \(x^{2q}\) at the end.

\subsection{Orders and low stages in integral homology}
\begin{proof}[Proof of the homological assertions of Theorem~\ref{thm:intro-onsets}]
Every \(P_p(A,B)\) satisfies \(B\geq p\) and \(A\geq2p+2\).
The first part \(t_1\geq2\) is multiplied by at least \(p\), and the last part \(t_l\) is at least two.
Equality therefore forces the unique composition \((2,2)\) with gap one.
For \(E_p(A,B)\) the last part is odd,
and since \(t_1\) and the total are even, some interior part must also be odd.
This forces \(B\geq p^2\) and \(A\geq2p^2+2p+1\).
Equality in degree requires \((2,1,1)\) with both gaps equal to one.

A summand of order at least \(p^e\) coming from a \(P\)-factor requires index at least \(p^{e-1}\),
and an \(E\)-factor can occur only for \(e = 1\), its degree then exceeding \(2p + 2\).
Positive classes coming from further factors, and positive homological shifts, strictly raise the degree.
Hence, the degree bound is attained only by the index \(p^{e-1}\) term of the unique factor \(P_p(2p+2,p)\),
with weight \(p^e\) and exact order \(p^e\).
Adjoining copies of the base point yields the same count of summands for every \(d\geq p^e\).
For \(d\geq1\) the \(p\)-primary exponent is therefore \(p^{\lfloor\log_p d\rfloor}\),
which gives the stated least common multiple.
If \(n = 0\) or \(d = 0\), the space is a point, while \(\operatorname{SP}^d(\mathbb{P}^1)\simeq\mathbb{P}^d\).

For odd degrees, all free terms have even degree.
If an exterior factor occurs, its positive terms have weight at least four and degree at least thirteen.
Equality in degree is attained only by the first term of \(E_2(13,4)\).
Without \(E\)-factors, an odd shift requires at least two distinct positive \(P\)-factors at the same prime,
of total weight at least four.
The unique factor of degree six is \(P_2(6,2)\),
and the degrees of two distinct positive terms then sum to at least \(6 + 8\);
with an odd shift the degree is at least \(15\).
\end{proof}

Adjoining the chosen point induces a split injection on integral homology by Steenrod's splitting \cite[(9.3), P.~75--76]{dold}.
For \(n\geq1\), choose a triangulation of \(\mathbb{P}^n\) based at this point.
The cofiber \(X_{n,d+1}/X_{n,d}\) is \((2d+1)\)-connected by \cite[Theorem~5.1]{kallel},
applied with connectivity one and symmetric degree \(d+1\).
The inclusion is a cofibration by compatible semialgebraic triangulation \cite[Theorem~4.5]{basu-triangulation}.
Thus,  the split injection is surjective through degree \(2d+1\).
For \(n=0\) every stage is a point.
It follows that the multiplicities \(\mu_{p,e}(n,d,k)\) are nondecreasing
in \(d\) and constant from stage \(d\) onward when \(k\leq2d+1\).

Write \(T_k(n,d)\) for the torsion subgroup of \(H_k(X_{n,d};\mathbb{Z})\).
\begin{proposition}
Let
\[
 A_n(x)=\sum_{i=2}^n\sum_{a=1}^{i-1}x^{2i+2a},
 \quad B_n(x)=\sum_{i=2}^n\sum_{a=1}^{i-1}x^{2i+4a}.
\]
Then
\begin{align*}
 T_{2q}(n,2)
  &\simeq(\mathbb{Z}/2)^{\,\max\{0,\min(n,q-1)-\lfloor q/2\rfloor\}},\\
 T_k(n,3)&\simeq(\mathbb{Z}/2)^{[x^k](1+x^2+\cdots+x^{2n})A_n(x)}
                  \oplus(\mathbb{Z}/3)^{[x^k]B_n(x)} .
\end{align*}
Thus, the total multiplicity of order two is \(n(n-1)/2\) for the symmetric square
and \((n+1)n(n-1)/2\) for the symmetric cube,
while the total multiplicity of order three for the cube is \(n(n-1)/2\).
\end{proposition}

\begin{proof}
For \(n\geq1\), the universal coefficient theorem gives the assertion f
or the symmetric square from the integral cohomology computed  by Boote and Ray  (see \cite[Theorem~1.1 and 8.9]{boote-ray}).
In the complex case, the torsion basis in degree \(2q+1\) is indexed by \(a+i=q\) with \(1\leq a<i\leq n\).
The point case is immediate.
For the cube, \eqref{eq:hom-exact} involves only the two-part factors \(P_2(2i+2a,2)\) and \(P_3(2i+4a,3)\) at index one.
A weight-two term can be accompanied by one free weight-one term,
while a torsion term of weight three contributes with no other positive weight factor.
\end{proof}

For \(X_{2,4}\), the only contributing torsion factors are \(P_2(6,2),P_2(10,4),E_2(13,4),P_3(8,3)\).
The index-one term of \(P_2(6,2)\) can be combined with free monomials of weight at most two,
whose degree enumerator is \(1+x^2+2x^4+x^6+x^8\).
Its index-two term has order four.
For \(P_3(8,3)\) the free degree enumerator is \(1+x^2+x^4\).
The resulting elementary divisors are
\[
\begin{array}{c|l}
 k&T_k(2,4)\\ \hline
 6&\mathbb{Z}/2\\
 8&\mathbb{Z}/2\oplus\mathbb{Z}/3\\
 10&(\mathbb{Z}/2)^3\oplus\mathbb{Z}/3\\
 12&\mathbb{Z}/4\oplus\mathbb{Z}/2\oplus\mathbb{Z}/3\\
 13&\mathbb{Z}/2\\
 14&\mathbb{Z}/2
\end{array}
\]
and the torsion vanishes in all remaining degrees.
The free ranks in degrees \(0,2,\ldots,16\) are \(1,1,2,2,3,2,2,1,1\).
By the universal coefficient theorem, the integral cohomological torsion in degree \(k +1\) is isomorphic,
as a group, to \(T_k(n,d)\).
\subsection{Modular Betti numbers}

For even \(m>0\), let \(\mathcal{A}(p,m)\) consist of the empty sequence
together with the nonempty sequences \(I=(a_1,\ldots,a_\ell)\) of positive integers satisfying
\[
 \begin{gathered}
 a_j\equiv0\text{ or }1\pmod{2(p-1)}\quad(1\leq j\leq\ell),\quad
 a_j\geq p a_{j+1}\quad (1\leq j<\ell),\\
 p a_1<(p-1)\left(m+\sum_j a_j\right),\quad a_\ell\neq1 .
 \end{gathered}
\]
Write \(D_m(I)=m+\sum_j a_j\) and \(w_p(I)=p^\ell\),
so \(D_m(\varnothing)=m\) and \(w_p(\varnothing)=1\).

\begin{proposition}
For \(b_{p,k}(n,d)=\dim_{\mathbb{F}_p}H_k(X_{n,d};\mathbb{F}_p)\),
\[
 \sum_{k,d\geq0} b_{p,k}(n,d)x^kz^d
 =\frac{1}{1-z}\prod_{i=1}^n\prod_{I\in\mathcal{A}(p,2i)}
 \begin{cases}
 (1-z^{w_p(I)}x^{D_{2i}(I)})^{-1},
   &p=2\text{ or }D_{2i}(I)\text{ even},\\
 1+z^{w_p(I)}x^{D_{2i}(I)},
   &p\text{ odd and }D_{2i}(I)\text{ odd}.
 \end{cases}
\]
If \(\tau_{p,k}=\sum_{e\geq1}\mu_{p,e}(n,d,k)\), with \(\tau_{p,-1}=0\),
then \(b_{p,k}(n,d)=\rho_k+\tau_{p,k}+\tau_{p,k-1}\).
\end{proposition}

\begin{proof}
Nakaoka's calculation for spheres gives the generators, their weights,
and the truncation to total weight at most \(d\) \cite[Main Theorem and Corollary~2]{nakaoka}.
The generators are polynomial at \(p=2\) and also in even degree at odd primes.
The odd degree generators at odd primes are exterior.
The field version of the wedge calculation, together with Dold's additive invariance, gives the stated dimension series.
The identity involving \(\tau_{p,k}\) follows from the homology universal coefficient theorem.
\end{proof}

For example, at \(p=2\) and \(X_{2,4}\) the relevant degree--weight
pairs are
\[
 (2,1),\ (4,1),\ (6,2),\ (7,2),\ (10,4),\ (11,4),\ (13,4).
\]
The resulting dimensions in degrees \(6,7,\ldots,16\) are \(3,1,4,1,5,3,4,3,3,1,1\),
in agreement with the torsion and free ranks above.
This checks the numbers of primary summands via the adjacent degree identity,
and their exponents come from \eqref{eq:hom-exact}.
For \(n=2,3,4\), \(2\leq d\leq8\), and every prime \(p\leq d\),
direct expansion of the mod-\(p\) and integral series gives the same dimension
in all \(2{,}019\) cases \((n,d,p,k)\) with \(0\leq k\leq 2nd\).

\section{Chow groups and geometric generators}\label{sec:double-bar}
\subsection{The elementary divisors of the Chow groups}

For the elementary divisor formula, fix a prime \(p\) and work over the local ring \(R=\mathbb{Z}_{(p)}\).
Labels are kept distinct even when their numerical parameters agree.
For each \(j\geq1\), let \(\mathcal{I}_j\) be an indexing set of labels \((a,w,h)\),
with finitely many labels in each weight.
Here \(a\) is the complex dimension, \(w\) is the symmetric degree,
and \(h\) is either \(0\) or \(p\).
We begin with \(\mathcal{I}_1=\{(1,1,0)\}\).
Each label \((a,w,h)\) in \(\mathcal{I}_j\) produces the following labels in \(\mathcal{I}_{j+1}\):
\begin{equation*}
 (a+1,w,h),\quad
 (p^t a+1,p^t w,p)\quad(t=1,2,\ldots).
\end{equation*}

\begin{theorem}\label{thm:bar-formula}
Let \(\mathcal{I}\) be the disjoint union of the sets \(\mathcal{I}_j\) for \(1\leq j\leq n\).
Then  \(\operatorname{CH}_q(\operatorname{SP}^d(\mathbb{P}^n))\otimes R\)
has one summand for every choice of nonnegative multiplicities \(k_\lambda\)
with \(\sum_\lambda k_\lambda a_\lambda=q\) and \(\sum_\lambda k_\lambda w_\lambda\leq d\).
If all used labels have \(h_\lambda=0\), the summand is \(R\).
Otherwise it is \(R/p^e\), where
\[
 e=\min_{\lambda:\, k_\lambda>0,\ h_\lambda=p}
          (1+v_p(k_\lambda)).
\]
The empty choice contributes one summand in dimension zero.
This determines the integral elementary divisors by taking each prime \(p\leq d\).
\end{theorem}

Equivalently, a label \(\lambda\in\mathcal{I}_j\) is encoded by a sequence \(0=b_1\leq b_2\leq\cdots\leq b_j\).
Its dimension is \(A(\mathbf{b})=\sum_{i=1}^j p^{b_i}\),
its weight is \(W(\mathbf{b})=p^{b_j}\),
and it is a torsion label precisely when \(b_j>0\).
Indeed, the step indexed by \(t\geq0\) places \(0\) before \(b_1+t,\ldots,b_j+t\).
For \(e\geq1\), define
\[
 G_{p,e}(u,z)=
 \prod_{j=0}^n\frac{1}{1-u^jz}
 \prod_{j=2}^n\prod_{\substack{0=b_1\leq\cdots\leq b_j\\ b_j>0}}
 \frac{1}{1-u^{\,p^{e-1}A(\mathbf{b})}
             z^{\,p^{e-1}W(\mathbf{b})}}.
\]
The multiplicity of \(\mathbb{Z}/p^e\) among the elementary divisors is then
\begin{equation}\label{eq:chow-exact}
 a_{p,e}(n,d,q)=[u^qz^d]\bigl(G_{p,e}(u,z)-G_{p,e+1}(u,z)\bigr).
\end{equation}
Indeed, a summand of order at least \(p^e\) requires every positive torsion label multiplicity to be divisible by \(p^{e-1}\),
and the two products count the same free monomials,
which cancel in the displayed difference.
All products are locally finite with respect to the symmetric degree grading.

The proof of this theorem occupies the remainder of Section~\ref{sec:double-bar}.

\subsection{Motivic reduction to affine quotients}

Over \(\mathbb{C}\), denote the integral Tate motive \(\mathbb{Z}(j)[2j]\) by \(T_j\).
For each tuple \(\mathbf{m}=(m_0,\ldots,m_n)\) of nonnegative integers with \(\sum_{j=0}^n m_j=d\), let
\[
 Y_{\mathbf{m}}=\prod_{j=1}^n\operatorname{SP}^{m_j}(\mathbb{A}^j).
\]
An empty product is a point.

\begin{proposition}
There is an additive decomposition compatible with integral Betti cycle classes,
\begin{equation}\label{eq:prefix-splitting}
 \operatorname{CH}_q(X_{n,d})
 \ \simeq\ \bigoplus_{\mathbf{m}}\operatorname{CH}_q(Y_{\mathbf{m}}).
\end{equation}
The corresponding summand in integral homology
is the Borel--Moore homology group \(H^{\mathrm{BM}}_{2q}(Y_{\mathbf{m}};\mathbb{Z})\).
\end{proposition}

\begin{proof}
Write \(M(V)\) for the motive of a complex variety \(V\) and \(M^c(V)\) for its motive with compact support.
We use the derived symmetric power product \(LS^m_{\mathrm{tr}}\)
in Voevodsky's connective category of motives with transfers.
The integral construction applies in characteristic zero,
and on representables it agrees with the motive of the coarse geometric symmetric product.
The projective bundle isomorphism \(M(\mathbb{P}^n)\simeq\bigoplus_{j=0}^n T_j\) may be used
in the connective category by its fully faithful comparison with effective motives.
Applying the direct sum formula then gives
\[
 M(\operatorname{SP}^d(\mathbb{P}^n))\simeq
 \bigoplus_{\mathbf{m}}\bigotimes_{j=0}^n LS^{m_j}_{\mathrm{tr}}(T_j).
\]
Here \(LS^a_{\mathrm{tr}}(T_0)=T_0\) and a zeroth power is the unit.
The required comparisons and the direct sum formula are in
\cite[Theorem~1.15, 1.21 and 2.31, Corollary~1.20, and Proposition~2.25--2.26 and 2.34]{voe}.
Explicitly, one extends the projective bundle isomorphism for smooth schemes to quasiprojective schemes,
takes the derived power there, and then restricts back to smooth test schemes.
Theorem~1.21 compares this restriction with the derived functor adjoining transfers.
Propositions~2.25--2.26 identify the symmetric products of representable functors
with the coarse geometric quotients.
The projective bundle formula is given in \cite[Corollary~15.5]{mvw}.

We next identify an individual factor, assuming \(j,m>0\).
Write \(V=(\mathbb{A}^j)^m,\ G=\mathfrak{S}_m,\ Q=V/G\)
and model \(T_j\) by the reduced motive of \(\mathbb{A}^j/(\mathbb{A}^j\setminus\{0\})\).
The relative quotient comparison \cite[Theorem~2.5, Corollary~2.11 and Proposition~2.12 and 2.26]{voe}
identifies \(LS^m_{\mathrm{tr}}(T_j)\) with the relative motive \(\operatorname{cofib}(M(Q\setminus\{0\})\rightarrow M(Q))\),
the homotopy cofiber of the indicated morphism.
To compare this with compact support,
take
\[
 W=\mathbb{P}(V\oplus\mathbb{C})/G,\quad D=\mathbb{P}(V)/G .
\]
These varieties are projective, and \(W\setminus D=Q\).
On \(W\setminus\{0\}\) the algebraic homotopy \([v:t]\mapsto[v:st]\), \(s\in\mathbb{A}^1\),
retracts onto \(D\), since \(v\neq0\) there.
This homotopy descends from the indicated \(G\)-equivariant homotopy before passing to the quotient.
Compact-support localization and Zariski excision \cite[Proposition~13.15 and Theorem~16.15]{mvw}
then give the following,
with \(M=M^c\) on the two proper varieties \(D\) and \(W\)
\cite[after Definition~16.13]{mvw}:
\begin{align*}
 M^c(Q)&\simeq\operatorname{cofib}\bigl(M(D)\rightarrow M(W)\bigr)\\
 &\simeq\operatorname{cofib}\bigl(M(W\setminus\{0\})\rightarrow M(W)\bigr)
 \simeq\operatorname{cofib}\bigl(M(Q\setminus\{0\})\rightarrow M(Q)\bigr).
\end{align*}
The tensor product formula for compactly supported motives \cite[Corollary~16.16]{mvw}
identifies the summand indexed by \(\mathbf{m}\)  with \(M^c(Y_{\mathbf{m}})\).
Applying \(\operatorname{Hom}(T_q,-)\) yields \eqref{eq:prefix-splitting}.
Here the identification with ordinary Chow groups follows from \cite[Proposition~19.18 and Corollary~19.19]{mvw}.
The Betti realization of these proper relative pairs \cite[Proposition~3.40, 3.41 and 3.43]{voe} gives the Borel--Moore comparison.
Compatibility on a cycle is checked as follows:
one closes its irreducible support in a compactification
and pushes the fundamental class of a smooth projective resolution of that closure.
The proper pushforward and then the relative localization give the usual cycle class \cite[Section~19.1]{fulton}.
In particular, the injectivity theorem \cite[Theorem~1.1]{ch}
for the projective symmetric product implies it on every summand.
\end{proof}

\subsection{Generators from coordinate strata}

Consider first \(Y=\operatorname{SP}^{m}(\mathbb{A}^j)\), with \(j,m>0\).
On its ordered cover let \(v_{ih}\) denote coordinate \(h\) of point \(i\).
Choose nested partitions \(\pi_0,\ldots,\pi_j\) of \(\{1,\ldots,m\}\).
The partition \(\pi_0\) has one block and \(\pi_h\) refines \(\pi_{h-1}\).
Define a complex linear subspace and an open subset by
\begin{align*}
 E_\pi&=\{v:\ v_{ih}=v_{i'h}\text{ if }i,i'\text{ belong to the same
 block of }\pi_h,\ 1\leq h\leq j\},\\
 E_\pi^\circ&=\{v\in E_\pi:\text{ distinct children of any block at
 level }h-1\text{ have different }h\text{-th coordinates}\}.
\end{align*}
Thus, on \(E_\pi^\circ\), the partition \(\pi_h\) is exactly the one determined
by equality of the first \(h\) coordinates.
Blocks at the final level may have size greater than one,
and distinct branches may reuse coordinate values once their paths have separated.
Let \(f:(\mathbb{A}^j)^m\rightarrow Y\) be the quotient morphism
and let \(S_\pi=f(E_\pi^\circ)\) and \(Z_\pi=f(E_\pi)_{\mathrm{red}}\).
Then
\[
 \overline{S_\pi}=Z_\pi,\quad
 \dim S_\pi=\sum_{h=1}^j|\pi_h|,
\]
where \(|\pi_h|\) denotes the number of blocks.
These statements follow from finiteness of \(f\) and density of \(E_\pi^\circ\).

\begin{proposition}\label{prop:prefix-generators}
For \(Y_{\mathbf{m}}\), choose one chain of partitions for each factor with \(j,m_j>0\).
Then the reduced products of the corresponding \(Z_\pi\) of total dimension \(q\)
generate \(\operatorname{CH}_q(Y_{\mathbf{m}})\) integrally,
and one representative per orbit under permutations of the point labels in each factor suffices.
\end{proposition}

\begin{proof}
The \(S_\pi\), indexed by orbits, partition \(Y\).
For a point of \(E_\pi\),
the partitions determined by equality of the first \(h\) coordinates coarsen \(\pi_h\) at every level.
Hence the closure of each stratum is a union of strata,
and its proper boundary has smaller dimension.
More explicitly, remove from \(E_\pi\) the finitely many hyperplanes of collisions between distinct siblings.
The distinct translates of the resulting open subset are disjoint.
In the union of translates of \(E_\pi\),
this gives an invariant open subset.
Its finite quotient is \(S_\pi\),
equipped with its reduced locally closed scheme structure.
Indeed the invariant ring functor for a finite group over \(\mathbb{C}\) is exact,
so invariant reduced closed subsets give the corresponding reduced closed quotients,
and invariant open restriction commutes with quotienting.
In particular \(S_\pi=E_\pi^\circ/N_\pi\),
where \(N_\pi\) is the subgroup preserving the chain of partitions.

View the chain as a rooted tree,
and mark every leaf at depth \(j\) by the number of point labels in it.
A subtree type comprises all descendant branches and their leaf multiplicities.
Automorphisms of the rooted tree that preserve leaf multiplicities permute children of the same type,
and every such tree automorphism lifts to \(N_\pi\).
The kernel permutes labels within final blocks and acts trivially on \(E_\pi\).

We construct the quotient stratum by assigning scalar coordinates at successive depths,
starting from a single root over a point.
At depth \(h-1\) the parents of each fixed type form a finite \'etale family over the current parameter space \(B\).
For each such parent and each child type, say with \(b\) children,
choose a monic polynomial of degree \(b\).
Its coefficients form \(b\) affine coordinates.
Taking the direct image of these trivial bundles along the finite \'etale parent families gives a vector bundle over \(B\).
Retain its open subset on which, at every parent,
each chosen polynomial has simple roots and polynomials of distinct types have disjoint roots.
The roots, marked by their types, provide the finite \'etale families of children for the next depth.
The open conditions can equivalently be imposed by discriminants
and pairwise resultants after \'etale localization.
After ordering the roots at each parent, this description recovers the distinct labeled coordinates on \(E_\pi^\circ\).
Forgetting the order is exactly the free action of the effective tree automorphisms.
This verifies the claimed scheme description by finite \'etale descent.

By homotopy invariance and localization \cite[Theorem~3.3(a) and Proposition~1.8]{fulton},
the group \(\operatorname{CH}_i\) of an open subset of a rank-\(r\) vector bundle
over \(B\) is a quotient of \(\operatorname{CH}_{i-r}(B)\).
Iterating from a point gives \(\operatorname{CH}_i(S_\pi)=0\) below its dimension.
Since the stratum is irreducible, its top Chow group is generated by its fundamental cycle.
Products of these strata admit the same description
by iterating towers after changing the base by each preceding factor.
Filtering \(Y_{\mathbf{m}}\) by the closed unions of product strata of dimension at most \(t\)
and applying localization at each step proves the proposition,
using the reduced closures to lift the fundamental cycles.
\end{proof}

To clarify the integral coefficient carried by a generator,
let \(E=\prod_j E_{\pi(j)}\), \(G=\prod_{j:m_j>0}\mathfrak{S}_{m_j}\) (the point factor being omitted),
and let \(f:E\rightarrow f(E)_{\mathrm{red}}\) be the restricted quotient.
If \(N=\{g\in G:gE=E\}\) and \(K=\{g\in G:g|_E=\operatorname{id}_E\}\), its generic degree is \(|N|/|K|\).
Indeed, a general point lies on no translate of \(E\) other than \(E\) itself, and has stabilizer \(K\).
Consequently,
\[
 f_*[E]=(|N|/|K|)\,[f(E)_{\mathrm{red}}].
\]
Each local sheet above the smooth quotient stratum carries its complex orientation.
This fixes the orientation of the reduced cycle
and accounts for the degree-one coefficient on an oriented quotient simplex in its smooth top stratum,
even when the covering degree exceeds one.

\subsection{Geometric operations on cycles}

Let \(C_j\) be the integral cellular differential graded algebra of the symmetric products of \(S^{2j}=(\mathbb{C}^j)^+\),
where the superscript \(+\) means one-point compactification.
This algebra is graded by symmetric degree and formed from the relative chains of consecutive stages.
Its weight-\(m\) component computes \(H_*^{\mathrm{BM}}(\operatorname{SP}^m(\mathbb{A}^j))\),
since the quotient by the preceding stage is the one-point compactification of this affine symmetric product.
For \(j=1\) the filtration reads \(\mathbb{P}^{m-1}\subset\mathbb{P}^m\).
Its usual cells give \(C_1=\Gamma(x)\), \(|x|=2\),
with multiplication given by the binomial degrees of polynomial multiplication.
Here \(\Gamma(x)\) denotes the divided power algebra on the fundamental class \(x\) of \(\mathbb{A}^1\)
in degree two and weight one.
There is one zero-cell, and the filtration is by subcomplexes.
Multiplication sends a product cell to the cell of summed weight
because degrees add under multiplication of monic polynomials.
The filtration and multiplication are thus normal in Milgram's sense.
Milgram \cite[Theorem~3.4]{mil} gives \(C_{j+1}=B^2(C_j)\),
where \(B\) is the reduced bar construction with shuffle multiplication and homological suspension.
The relative cells in that theorem are labeled by bar words ordered by one real coordinate.
Adding a common complex coordinate to all the points adds two successive words of length one.
Thus on chains the corresponding suspension is \(z\mapsto [[z]]\), up to orientation.
Algebraically this operation, denoted by \(\sigma\),
is exterior product with \([\mathbb{A}^1]\) followed by proper pushforward
along the inclusion of the common-coordinate locus.
That locus is closed and isomorphic to \(\mathbb{A}^1\times\operatorname{SP}^m(\mathbb{A}^j)\),
as one sees on the ordered covers by descent of the common coordinate (which is also given by its average).
Thus \(\sigma\) maps \(\operatorname{CH}_q(\operatorname{SP}^m(\mathbb{A}^j))\) to \(\operatorname{CH}_{q+1}(\operatorname{SP}^m(\mathbb{A}^{j+1}))\).

For \(j\geq1\), consider the graded commutative monoid with components \(M_m=\operatorname{SP}^m(\mathbb{A}^j)\)
and unit \(M_0=\operatorname{Spec}(\mathbb{C})\).
This quasi-projective monoid has finite addition maps by \cite[Lemma~1.1(iii), P.~2218]{mp}.
Moonen and Polishchuk \cite[Theorem~1.6, P.~2222]{mp} give geometric divided powers \(\gamma_k\)
on its positive dimensional Chow groups.
On an irreducible positive-dimensional cycle these push the fundamental cycle of its \(k\)-th symmetric product along addition.
They extend to \(R\) by \(\gamma_k(cz)=c^k\gamma_k(z)\).
In particular they are defined on Chow classes before realization.

The tree description of Proposition~\ref{prop:prefix-generators} shows
that every indicated generator for a symmetric product of \(\mathbb{A}^{j+1}\) is constructed
at the root of its tree  as \(\prod_T\gamma_{b_T}(\sigma z_T)\),
with \(z_T\) the cycles of the distinct child subtree types and \(b_T\) their multiplicities.
Here the Pontryagin product is induced by exterior product and pushforward along addition.
On the dense stratum the first coordinates are distinct across the children,
so the unordered groups of children, including their types, are recovered uniquely.
The proper map from the product of their symmetric products to the indicated closure therefore has generic degree one.
This proves the identity with the reduced fundamental cycle,
including its integral multiplicity.
The induction starts at \(j=1\),
where the class of each whole affine symmetric product is \(\gamma_m(x)\)
and the smaller dimensional classes vanish.

The root identity and the vanishing of \(\operatorname{CH}_i(\mathbb{A}^m)\)
for \(i<m\) allow us to use full affine symmetric products at the innermost level.
In Milgram's cells \cite[Theorem~3.4]{mil}, the outer bar word records the ties in the first real coordinate,
and the inner words record those in the second real coordinate within each outer tie.
Thus each open cell has a fixed pattern of equalities in the first complex coordinate.
Iterating inside its subwords gives the same assertion for all subsequent prefix equalities,
up to relabeling.
The last coordinate is unrestricted. The resulting closed supports are therefore cellular subcomplexes.
For a single common-coordinate suspension its top chain is the double word of length one on the original chain.
In a cellular chain module the geometric divided power of such a top fundamental chain \(z\) is \(z^{*k}/k!\),
where \(*\) denotes the shuffle product.
Indeed, the ordered product has generic degree \(k!\) over the symmetric product,
and the cellular chain records oriented degrees on top cells.
The equality can equally be checked in top Borel--Moore homology of the image subcomplex,
where a class has a unique cellular top cycle.
Both chains lie in free modules.
Thus, the normalized shuffle power agrees with the geometric chain,
including when its homology class has torsion.

\subsection{A bar comparison preserving the required cycles}

All chain algebras in what follows are over \(R\),
augmented and free as \(R\)-modules, with finite free modules in each bidegree.
Each generator \(x\) has positive symmetric weight \(w(x)\), and \(|x|\) denotes its homological degree.
Write \(\Lambda(y)\) for the exterior algebra on \(y\).
For an even cycle \(x\) of positive degree,
set
\[
 P_0(x)=\Gamma(x),\quad
 P_h(x)=\Gamma(x)\otimes\Lambda(y),\quad dy=h x,\quad |y|=|x|+1
 \quad (h\in pR,\ h\neq0).
\]
The weight of \(y\) equals that of \(x\).
Normalize \(X_0(x)=x,\ X_{i+1}(x)=X_i(x)^p/p\).
Legendre's formula gives \(X_i(x)=c_i\gamma_{p^i}(x)\) with \(c_i\in R^\times\).
The \(p\)-adic digits of \(k\) show that the monomials in the \(X_i\)
with exponents less than \(p\) are an \(R\)-basis of \(\Gamma(x)\).

\begin{lemma}\label{lem:marked-double-bar}

Let \(A=P_h(x)\), possibly with \(h=0\).
Then the double bar admits a quasi-isomorphism
of augmented shuffle-commutative differential graded algebras from a tensor product
\[
 P_h(s_0)\otimes\bigotimes_{i\geq1}P_p(s_i)\otimes U
 \longrightarrow B^2 A .
\]
Here \(U\) is an augmented factor whose unit is split by its augmentation,
and \(s_i\) maps to \([[X_i(x)]]\) up to sign.
Weights and degrees of \(s_i\) are \(p^i w(x)\) and \(p^i |x|+2\), respectively.
\end{lemma}

\begin{proof}
Resolve the augmentation over \(\Gamma(x)\) by adjoining exterior generators \(e_i\)
and even divided power generators \(t_i\) with
\[
 d e_i=X_i(x),\quad
 d t_i=X_i(x)^{p-1}e_i-p e_{i+1}\quad (i\geq0).
\]
Even divided powers carry differential \(d\gamma_b(t)=\gamma_{b-1}(t)\,dt\).
Their weights are forced by the differential.
Modulo \(p\) this is a tensor product of resolutions over \(\mathbb{F}_p[X_i]/X_i^p\),
with alternating differentials \(X_i\) and \(X_i^{p-1}\) on their free bases.
Each is exact in positive degree.
Since every fixed positive weight is a bounded complex of finite free \(R\)-modules,
the assertion over \(R\) follows by the universal coefficient sequence and Nakayama's lemma.
For \(A=P_h(x)\), \(h\neq0\), adjoin also an even divided power generator \(u\) with \(du=y-h e_0\).
Replacing \(y\) by \(y-h e_0\) exhibits a tensor factor \(\Lambda(y-h e_0)\otimes\Gamma(u)\) acyclic above its unit.
The full construction resolves \(R\) over \(A\).

For an odd generator \(e\) let \(E_0(e)=\Lambda(e)\).
For nonzero \(h\in pR\), define \(E_h(e)=\Lambda(e)\otimes\Gamma(t)\),
where \(dt=h e\), \(|t|=|e|+1\) and \(w(t)=w(e)\).
After augmentation over \(A\) the resolution above gives the model
\[
 E_h(e_0)\otimes\bigotimes_{i\geq1}E_p(e_i)\longrightarrow BA ,
\]
with a sign change on even partners as necessary.
We describe the comparison map on the marked cycles.
In the augmented bar resolution \(A\otimes BA\),
send \(e_i\) to \(1\otimes[X_i(x)]\) with the transgression sign convention.
Lift each subsequent generator to a primitive of the prescribed differential
using the contracting homotopy of the augmented bar \cite[Chapter~X, (10.6) and Theorem~10.4]{maclane},
which gives a primitive in \(1\otimes (BA)_+\), where \((BA)_+\) is the augmentation ideal.
For even primitives all divided powers exist there by the normalized shuffle formula.
This follows by grouping the shuffles into free orbits under permutation of the identical even degree factors;
signs agree on each orbit.
It also holds for sums by the divided power addition law.
The chain rule follows from the ordinary power rule in a torsion free module.
Odd squares vanish by graded commutativity and torsion-freeness.
This defines a multiplicative map of resolutions lifting the unit.
Both resolutions are semifree as differential graded \(A\)-modules:
filter their displayed free bases by the chain degree of the generators outside \(A\),
for which the differential lowers that degree.
The bar has the same property.
Consequently tensoring the comparison over \(A\) with \(R\) computes its derived tensor
and gives the asserted quasi-isomorphism with \(e_i\mapsto[X_i(x)]\).

For the next bar, \(E_0(e)\) has resolution obtained by adding \(\Gamma(s)\), \(ds=e\),
with final algebra \(P_0(s)\).
For \(E_h(e)\), \(h\neq0\), one first adjoins the same \(\Gamma(s)\).
Then \(t'=t-hs\) is a closed divided power variable,
by the divided power addition law; the triangular change from \(t,s\) to \(t',s\) is invertible.
Resolve \(\Gamma(t')\) by the construction just used,
with odd \(f_i\), even \(g_i\).
This yields a resolution since the other pair \(\Lambda(e)\otimes\Gamma(s)\) contracts onto its unit.
After augmentation over \(E_h(e)\) its differential includes
\[
 df_0=-hs,\quad dg_i=X_i(-hs)^{p-1}f_i-p f_{i+1}.
\]
Replace \(f_{i+1}\) by \(-dg_i/p\) for each \(i\geq0\).
The coefficients are integral in \(R\), since \(p\mid h\),
and the change of exterior generators is triangular with unit diagonal.
The new generators are cycles.
Thus, this final algebra is a tensor product of \(P_h(s)\) and factors of the form \(E_p\).
In the comparison with the augmented bar resolution of \(E_h(e)\),
send \(s\) to \(1\otimes[e]\), with the chosen transgression sign.
Once \(s\) is fixed, use the same contraction to lift the images of the prescribed differentials of the \(f_i\),
then those of the \(g_i\).
Each prescribed image is a cycle by the differential identities in the resolution.
The normalized shuffle powers again give the images of the divided powers of each even lift.
After augmentation the comparison gives a quasi-isomorphism to \(BE_h(e)\) carrying \(s\) to \([e]\), up to sign.
For \(E_0(e)\) the same assignment of \(s\) gives the comparison.

For augmented algebras \(D\) and \(F\) as above,
the natural shuffle map \(BD\otimes BF\rightarrow B(D\otimes F)\)
is a multiplicative quasi-isomorphism \cite[Chapter~X, Section~12, (12.1) and Theorem~12.1--12.2]{maclane}.
Bar preserves the quasi-isomorphisms used here by the filtration by bar length,
with comparison of the tensor powers of the augmentation ideals.
All arguments for infinite families reduce to finitely many factors at fixed symmetric degree.
On a single factor tensored with the units of the others,
the shuffle comparison is the bar of the inclusion of that factor.
It sends \([e_i]\) to the length-one word on the included \(e_i\).
Applying the bar of the first comparison sends that word to \([[X_i(x)]]\), up to sign.
This gives the required marked cycles.
\end{proof}

\subsection{Identification of the Chow image}

\begin{proof}[Proof of Theorem~\ref{thm:bar-formula}]

Inductively model \(C_j\otimes R\) by a tensor product of the \(P_{h_\lambda}(x_\lambda)\) for \(\lambda\in\mathcal{I}_j\)
and an augmented remaining algebra.
Take the identity at \(j=1\).
Use Lemma~\ref{lem:marked-double-bar},
the shuffle maps and the bar of the previous comparison
to construct a quasi-isomorphism of augmented differential graded algebras
from this model to \(C_j\otimes R\) at every stage.
By that lemma, the recursive comparison maps the marked even cycle \(\gamma_k(x_\lambda)\)
to the normalized shuffle power of the marked geometric cycle.
This follows on chains by multiplying by \(k!\) in the torsion free target.
The starting generator is the fundamental cycle of \(\mathbb{A}^1\);
the operation on a new generator is exactly complex suspension of a unit multiple of a divided power of an earlier generator.
Consequently all monomials in these marked divided powers are algebraic.

Conversely, assume in stage \(j\) that the marked monomials span the image.
By injectivity from \eqref{eq:prefix-splitting},
this is an additive generating list for the localized Chow groups.
The geometric root formula and the divided power identities
then reduce the next stage to the divided powers of suspensions of these monomials.
Suspension of a product of two positive-weight cycles is zero in homology:
the length-one word on their product is the boundary, up to sign,
of their length-two word.
Suspending again preserves this boundary.
For \(k>1\) that is not a power of \(p\), one can choose \(0<b<k\) with \(\binom{k}{b}\) prime to \(p\),
by the base-\(p\) digit expansion.
Thus \(\gamma_k(x_\lambda)\) itself is decomposable over \(R\).
The only suspensions that need be retained are therefore those of \(x_\lambda\) and \(\gamma_{p^i}(x_\lambda)\) for \(i>0\).
They are exactly the new marked labels, up to units.
The vanishing observed in homology holds on Chow groups by injectivity,
so it is legitimate to take geometric divided powers after these reductions.
This proves the span equality in the next stage.

In \(P_h(x)\) the coefficient of \(\gamma_k(x)\) in the differential of \(y\gamma_{k-1}(x)\) is \(hk\).
For fixed positive \(k\) this is a two-term free complex
when \(h\neq0\), and it is a single free generator when \(h=0\).
Over distinct factors, the bottom homological degree of the tensor of these complexes
has precisely the ordinary tensor of their cyclic groups.
More explicitly, the incoming image on this one generator is the ideal generated
by the nonzero \(h_\lambda k_\lambda\).
Its valuation is the minimum in the statement.
Distinct tuples belong to independent summands of the chain model
by the divided power index grading per factor (the odd partner with \(k-1\) copies has index \(k\)).
The remaining augmented algebra splits off its unit, so it imposes no further relation.
For products \(Y_{\mathbf{m}}\) the same argument applies to the external product,
since the tree generators are products and the cellular chain model is the tensor product of the factors.
Finally \eqref{eq:prefix-splitting} sums over the choices of \(\mathbf{m}\);
unused weight is filled uniquely by \(m_0\).
\end{proof}

\section{The cokernel of the cycle class map}\label{sec:main-defect}

\begin{proof}[Proof of the cokernel formula in Theorem~\ref{thm:intro-groups}]
The splitting theorem \cite[Theorem~1.1]{ch} makes the multiplicity \(c_{p,e}(n,d,q)\) of \(\mathbb{Z}/p^e\) in \(D_q(n,d)\)
the difference between the corresponding homological and Chow multiplicities.
The common free rank is \(\rho_{2q}\). Combining \eqref{eq:hom-exact}
and \eqref{eq:chow-exact}, with \(u=x^2\) and \(\Delta_e L_e=L_e-L_{e+1}\),
gives
\begin{equation}\label{eq:defect-box}
 c_{p,e}(n,d,q)=[x^{2q}z^d]\left\{
 \frac{R_n^H(x,z)}{1+x}\,\Delta_e Q_{p,e}(x,z)
       -\Delta_e G_{p,e}(x^2,z)\right\}.
\end{equation}
For \(n=1\), the symmetric product is \(\mathbb{P}^d\).
For \(n=0\) or \(d=0\) it is a point.
Both groups in the cycle class map vanish for \(q>nd\).
\end{proof}

\subsection{Counting the remaining summands directly}
Call a positive Milgram factor \emph{marked}
if all the parts \(t_1,\ldots,t_l\) in its composition are even.
It then has type \(P\).
In the homology expansion fix a prime and choose a nonempty set of \(m\) distinct indexed factors,
one positive index in each, and a shift \(0\leq v\leq m-1\).
Choose any monomial of \(R_n^H\) for the free factors and the base point,
and impose exact total degree \(2q\), weight \(d\),
and exact order \(p^e\) as in Section~\ref{sec:integral-homology}.

\begin{proposition}\label{prop:positive}
Omit the choices with \(v=0\) and every selected factor marked.
Sum \(\binom{m-1}{v}\) over all remaining choices,
counting free  monomials with multiplicity.
The result is \(c_{p,e}(n,d,q)\).
\end{proposition}
\begin{proof}
For the suffix sums \(S_j\) used in the homology formula, set \(S_l=0\).
Given a marked composition of \(2i\),
form the nondecreasing list \(\mathbf{b}\) in which \(S_j\) appears \(t_j/2\) times, starting at \(S_l=0\).
There are \(i\) entries, \(2A(\mathbf{b})=A\),
and \(W(\mathbf{b})=B\).
Conversely, the run lengths of \(\mathbf{b}\),
read backwards and doubled, recover the \(t_j\);
successive distinct exponents recover the positive gaps \(s_j\).
This gives a bijection of indexed labels, even when numerical bidegrees coincide.
The positive indices in the marked factors are exactly the multiplicities
in the Chow formula and give the same minimum \(p\)-exponent.
At \(v=0\) each such selection contributes one, with the same free choices.
Cancelling these tallies in \eqref{eq:defect-box} proves the assertion.
\end{proof}

This counts the abstract isomorphism type of the quotient.
The count is independent of the choice of an additive splitting.

\subsection{First occurrence at a fixed prime power}\label{sec:sharp-coker}

\begin{proof}[Proof of Theorem~\ref{thm:intro-onsets} for the cokernel]
For an even degree contribution to the count in Proposition~\ref{prop:positive}
there are three possibilities,
which may overlap.

Set \(t=p^{e-1}\) as in the theorem.
First, an unmarked polynomial factor requires at least two odd interior parts
since the total is even and both endpoints are even.
It requires weight at least \(p^3\) and half degree at least \(p^3+p^2+p+1\);
these follow from the four minimal effective part sizes \(2,2,2,2\) in the weighted degree formula.
At exponent at least \(p^e\) both lower bounds must be multiplied by \(t\).
No such polynomial occurs on the plane.

Second, an exterior factor has odd degree and order \(p\).
It cannot contribute alone in even degree.
Its least weight and degree are \(p^2\) and \(2p^2+2p+1\),
attained by the composition \((2,1,1)\) with both jumps one.
Together with the least polynomial factor, coming from \((2,2)\),
and a Tor shift of one, this gives weight \(p^2+p\) and cycle dimension \(p^2+2p+2\).
These are lower bounds for every even contribution involving an exterior factor:
a second exterior factor already has degree strictly greater than \(2(p+1)+1\),
and with just one exterior factor an odd shift is necessary.

Third, if only marked factors occur,
a surviving even shift is at least two,
requiring three distinct factors.
For the plane their  three least weights are \(p,p^2,p^3\),
with respective half degrees \(p+1,p^2+1,p^3+1\).
For \(n\geq3\) there are three distinct factors of weight \(p\).
The least possible sum of three distinct initial half degrees is \(s_n(p)\),
attained by such a triple. Indeed a weight-\(p\) label has half degree \(a+bp\) for \(a,b\geq1\), \(a+b\leq n\).
The three smallest values, counted with their indices, are \(1+p,2+p,1+2p\) for \(n=3\),
and \(1+p,2+p,3+p\) for \(n\geq4\) (ties may occur).
All higher weights have half degree at least \(1+p^2\).
To contribute order at least \(p^e\), each positive polynomial index is a multiple of \(t\).
Taking index exactly \(t\) in three factors and shift two gives order exactly \(p^e\).

Comparing these lower bounds proves the table.
For \(n\geq3\) the exterior construction has strictly smaller cycle dimension
than the marked triple only at \(p=2\), when its weight is \(6=3p\).
In a tie the marked triple already realizes the minimum at \(3p\).
Adjoining copies of the base point gives the same contribution to the counting formula
at every larger symmetric degree.
\end{proof}

\section{Low codimension and finite symmetric products}\label{sec:examples}
\subsection{The cokernel in low codimension}

Recall  an order two direct summand in the codimension two cokernel for \(n\geq3\) and \(d\geq6\)
was exhibited in \cite[Theorem~1.2]{ch}.
The following argument determines the whole cokernel, including the case \(n=2\).

\begin{proof}[Proof of the cokernel assertions in Theorem~\ref{thm:intro-low}]
For a term of symmetric weight \(W\) and real degree \(k\), define its deficit to be \(2nW-k\).
In codimension two the total deficit is four.
For a factor with bidegree \((A,B)\),
define \(\delta=2nB-A\).
Since \(t_1\) is even and \(p^{S_j}\leq B/2\) for \(1<j<l\),
the terms \(t_j(B-p^{S_j})-(t_j\bmod2)p^{S_j}\) are nonnegative.
Hence \(\delta\geq2(n-i)B+t_l(B-1)\).
In particular, a \(P\) has \(\delta\geq2(B-1)\geq2\), and an \(E\) has \(\delta\geq B-1\geq3\).
At positive index \(s\) the respective deficits are \(s\delta\) and \(s(\delta-1)+1\), respectively.
The total deficit is the sum of these deficits and the nonnegative free deficits, less the shift \(v\).

With \(m\geq4\) positive factors it is at least \(2m-(m-1)>4\).
With three, equality requires shift two and three distinct factors of deficit two.
There is only one such factor,
the index-one \(P\) at \(p=2,\ i=n,\ (t_1,t_2)=(2n-2,2),\ s_1=1\).
A single unmarked \(P\) has \(B\geq p^3\);
a single \(E\) has odd degree; and a single marked \(P\) cancels.
For two factors, an unmarked \(P\) again has too large a deficit.
Two marked \(P\)'s cancel in even degree,
and two \(E\)'s have deficit at least six at their only even shift.
A contributing pair must therefore have one \(E\) of deficit three and one \(P\) of deficit two, at shift one.
The former is uniquely the index-one factor at \(p=2,\ i=n\) with \((t_1,t_2,t_3)=(2n-2,1,1)\) and both gaps one.
Indeed equality forces \(B=4,\ t_3=1\),
and vanishing internal contribution forces \(t_2=1\).
The pair uses six points, has exact order two,
and all remaining weight must go to the unique free top-dimensional label.
The same bounds show that the cokernel vanishes in codimension one.
With two or more positive factors the deficit is at least \(2m-(m-1)\geq3\).
With one factor the unmarked \(P\) has deficit at least fourteen, the \(E\) has odd degree,
and the marked \(P\) is among the cancelled terms.
\end{proof}

To obtain the multiplicity at \(q=10\) in Theorem~\ref{thm:intro-onsets},
the proof in Section~\ref{sec:sharp-coker} leaves only the first terms of \(E_2(13,4)\)
and \(P_2(6,2)\) with shift one.
Both labels are unique.
Their combined weight is six, and the base point accounts for the remaining weight.

\begin{table}[htbp]
\centering
\caption{
Complete nonzero cokernels at four finite stages.
The entries in the last column are the multiplicities of \(\mathbb{Z}/2\),
in order of increasing \(q\).
For these four pairs \((n,d)\), all other cokernels vanish.
}
\label{tab:smallcoker}
\begin{tabular}{rrll}\toprule
\(n\)&\(d\)&cycle dimensions \(q\)&multiplicities\\\midrule
2&6&10&1\\
2&7&10--12&1, 1, 1\\
2&8&10--14&1, 1, 3, 2, 1\\
3&6&10--16&1, 2, 3, 3, 2, 1, 1\\\bottomrule
\end{tabular}
\end{table}

In the first row of Table~\ref{tab:smallcoker},
the \(2\)-primary part of \(\operatorname{CH}_{10}\) is \(\mathbb{Z}/4\oplus\mathbb{Z}/2\);
that of \(H_{20}\) is \(\mathbb{Z}/4\oplus(\mathbb{Z}/2)^2\).
Both groups also have free rank two and one summand of order three.

A higher-order example occurs at \((n,d,q)=(3,12,25)\).
The common free rank is \(16\).
The two rows in the following display are exact elementary divisor multiplicities:
\[
\begin{array}{c|rrrrrrrr}
\text{order}&2&3&4&5&7&8&9&11\\\hline
\operatorname{CH}_{25}&357&60&37&15&5&7&3&1\\
H_{50}&1111&61&38&15&5&7&3&1
\end{array}
\]
Thus \(D_{25}(3,12)\simeq(\mathbb{Z}/2)^{754}\oplus\mathbb{Z}/3 \oplus\mathbb{Z}/4\).
The order-four term also follows from the three marked weight-two factors with initial half degrees \(3,4,5\).
Using index two in each and shift two gives real degree \(50\),
weight \(12\), and minimum order four.

\subsection{Stabilization and small symmetric products}

Write \(\mathcal{R}_n(u,z)=\prod_{i=0}^n(1-zu^i)^{-1}\)
 and \(r_{n,d}(q)=[u^qz^d]\mathcal{R}_n(u,z)=\rho_{2q}\),
 so \(R_n^H(x,z)=\mathcal{R}_n(x^2,z)\).
 The addition of a fixed point induces isomorphisms on both \(\operatorname{CH}_q\)
 and \(D_q\) once \(d\geq q\), by \cite[Theorem~5.3]{ch}.
 In this range the free rank is \([u^q]\prod_{i=1}^n(1-u^i)^{-1}\).
Let \(L_d=\operatorname{lcm}(1,\dots,d)\) for \(d\geq1\) and \(L_0=1\).
Then the elementary divisor formulas show that \(L_d\) kills the Chow torsion and the cokernel.
Stability permits replacing \(L_d\) by \(L_{\min(d,q)}\).
In a fixed dimension, the existence of an element of order \(p^e\)
in either group requires \(p^e\leq d\) and \((p+1)p^{e-1}\leq q\).

Define the finite polynomials
\begin{align*}
&\mathcal{A}_n(u)=\sum_{i=2}^n\sum_{a=1}^{i-1}u^{i+a},\qquad
\mathcal{B}_n(u)=\sum_{i=2}^n\sum_{a=1}^{i-1}u^{i+2a},\\
&\mathcal{G}_n(u)=\sum_{i=2}^n\sum_{a=1}^{i-1}u^{i+4a},\qquad
\mathcal{J}_n(u)=\frac{\mathcal{A}_n(u)^2-\mathcal{A}_n(u^2)}{2},\\
&\mathcal{C}_n(u)=\sum_{i=2}^n\sum_{a=1}^{i-1}u^{i+3a}
 +\sum_{i=3}^n\sum_{\substack{a,b\geq1\\a+b\leq i-1}}u^{i+3a+b}.
\end{align*}
Here \(\mathcal{J}_n\) counts unordered pairs of distinct indexed monomials of \(\mathcal{A}_n\),
so it has nonnegative integral coefficients.

\begin{theorem}\label{thm:small-chow}
For \(0\leq d\leq5\) the cycle class map is an isomorphism in every cycle dimension.
Write \(\langle F\rangle=[u^qz^d]\mathcal{R}_n(u,z)F\).
The groups \(\operatorname{CH}_q(X_{n,d})\)
and \(H_{2q}(X_{n,d};\mathbb{Z})\) have common rank \(r_{n,d}(q)\),
and the nonzero elementary divisor possibilities have the following multiplicities:
\[
\begin{array}{c|l}
\text{order}&\text{multiplicity}\\\hline
2&\langle z^2 \mathcal{A}_n(u)+z^4(\mathcal{C}_n(u)+\mathcal{J}_n(u))\rangle\\
4&\langle z^4 \mathcal{A}_n(u^2)\rangle\\
3&\langle z^3 \mathcal{B}_n(u)\rangle\\
5&\langle z^5 \mathcal{G}_n(u)\rangle .
\end{array}
\]
\end{theorem}
\begin{proof}
The thresholds in Section~\ref{sec:sharp-coker} give surjectivity through symmetric degree five.
For the multiplicities, use Theorem~\ref{thm:bar-formula}.
At weight \(p\), a positive torsion label of length \(i\) has \(a\) exponents equal to one and the rest zero,
hence dimension \(i+(p-1)a\).
At weight four for \(p=2\),
the entries equal to two and to one contribute increments \(3a\) and \(b\), respectively.
The case \(b=0\) and the cases \(b\geq1\) give the two terms of \(\mathcal{C}_n\).
A second divided power of a weight-two label gives a weight-four summand of order four and twice the cycle dimension.
Two different weight-two labels give the order-two terms in \(\mathcal{J}_n\).
For the primes three and five, only index one at weight \(p\) fits in the range.
Free labels fill the remaining weight.
\end{proof}

In particular, the first three cycle dimensions \(q=0,1,2\) are torsion free.
For any condition \(E\), let \(\mathbf{1}_{E}\) be \(1\) when \(E\) holds and \(0\) otherwise.
Write \(I_{a,b}=\mathbf{1}_{\{n\geq a,\ d\geq b\}}\).
For \(q=3,4,5\), the full torsion is
\[
\begin{array}{c|l}
q&\operatorname{tors}\operatorname{CH}_q(X_{n,d})\\\hline
3&(\mathbb{Z}/2)^{I_{2,2}}\\
4&(\mathbb{Z}/2)^{I_{3,2}+I_{2,3}}
    \oplus(\mathbb{Z}/3)^{I_{2,3}}\\
5&(\mathbb{Z}/2)^{I_{2,3}+2I_{2,4}+I_{3,2}+I_{3,3}+I_{4,2}}
    \oplus(\mathbb{Z}/3)^{I_{2,4}+I_{3,3}} .
\end{array}
\]
These entries are obtained by taking coefficients in Theorem~\ref{thm:small-chow} with \(d\) replaced by \(\min(d,q)\).

\subsection{Chow groups in codimensions one and two}

When \(n\geq2\) and \(d=1\), the two Chow groups in codimensions one and two are both infinite cyclic.

\begin{proof}[Proof of the Chow assertions in Theorem~\ref{thm:intro-low}]

In the Chow grading give a term of degree \(a\) and weight \(w\) the deficit \(nw-a\).
A positive torsion label \(\mathbf{b}\) of length \(j\), dimension \(A(\mathbf{b})\),
and weight \(w\geq2\) has deficit at least \((n-j)w+w-1\),
since at least one entry in the sum for \(A(\mathbf{b})\) is one.
Deficit one occurs only for the label of length \(n\) with one zero exponent and all other exponents equal to one at \(p=2\).
Its index-one contribution has weight two and order two.
Its second divided power has deficit two and contributes order four at weight four.
Its index-one term also combines with the unique free label of deficit one,
giving order two at weight three.
An initial label of deficit two either has weight two and two zero exponents, with \(n\geq3\),
or weight three and one zero exponent.
Both have length \(n\) and all the other exponents  equal to one.
Their orders are two and three, respectively.
Two distinct initial torsion labels of deficit one cannot occur,
since that label is unique.
In each case all unused weight is filled by the free label of deficit zero.
The free Chow monomials of deficits one and two give the asserted ranks.
\end{proof}

By Theorem~\ref{thm:intro-low}, the corresponding homology group \(H_{2nd-4}(X_{n,d};\mathbb{Z})\)
has the same elementary divisors, with an additional summand \(\mathbb{Z}/2\) for \(d\geq6\).
For example, when \((n,d)=(3,6)\),
the Chow group \(\operatorname{CH}_{16}\) is \(\mathbb{Z}^2\oplus\mathbb{Z}/12\oplus(\mathbb{Z}/2)^2\)
and \(H_{32}\) is \(\mathbb{Z}^2\oplus\mathbb{Z}/12\oplus(\mathbb{Z}/2)^3\).

Let \(U_{n,d}\) be the unordered configuration space of \(d\) distinct points of \(\mathbb{P}^n\).
For \(n\geq3\) and \(d\geq1\), write \(H^3_{\mathrm{nr}}\)
for unramified cohomology and \((2)\) for the second Tate twist.
The comparison in \cite[Theorem~6.2]{ch}
identifies \(H^3_{\mathrm{nr}}(U_{n,d},\mathbb{Q}/\mathbb{Z}(2))\) with \(D_{nd-2}(n,d)\).
For every integer \(m\geq1\), it identifies the subgroup killed by \(m\)
with \(H^3_{\mathrm{nr}}(U_{n,d},\mathbb{Z}/m(2))\).
Consequently the former group is \(\mathbb{Z}/2\) for \(d\geq6\) and zero for \(d\leq5\).
The latter group is \(\mathbb{Z}/2\) exactly when \(d\geq6\) and \(m\) is even,
and is zero otherwise.

\subsection{Orders of Chow classes and the projective plane}

\begin{proof}[Proof of the Chow assertions in Theorem~\ref{thm:intro-onsets}]

Each torsion label has weight at least \(p\) and dimension at least \(p+1\).
To have order at least \(p^e\), its positive index must be a multiple of \(p^{e-1}\).
Equality in the dimension bound forces the single label \((0,1)\) of length two with index \(p^{e-1}\).
It has weight \(p^e\) and exact order \(p^e\).
The remaining weight is supplied by the base point, whose generating series is \((1-z)^{-1}\).
Taking the maximum prime power for every \(p\leq d\) gives the exponent.
\end{proof}

For the projective plane the only nonfree labels at \(p\) are \((0,s)\), \(s\geq1\).
With \(t=p^{e-1}\), the series specializes to
\[
 G_{p,e}=\frac{1}{(1-z)(1-zu)(1-zu^2)}
          \prod_{s\geq1}\frac{1}{1-z^{\,tp^s}u^{\,t(1+p^s)}}.
\]
Table~\ref{tab:plane} lists the Chow groups when \(d=8\).
The first summand of order eight occurs in cycle dimension twelve.
\begin{table}[htbp]\centering
\caption{
The Chow groups \(\operatorname{CH}_q(\operatorname{SP}^8(\mathbb{P}^2))\).
Each column \(m_t\) is the multiplicity of \(\mathbb{Z}/t\).
A dash denotes zero.
}\label{tab:plane}
\small\begin{tabular}{rrrrrrrr}\toprule
\(q\)&rank&\(m_2\)&\(m_4\)&\(m_8\)&\(m_3\)&\(m_5\)&\(m_7\)\\\midrule
0 & 1 & -- & -- & -- & -- & -- & --\\
1 & 1 & -- & -- & -- & -- & -- & --\\
2 & 2 & -- & -- & -- & -- & -- & --\\
3 & 2 & 1 & -- & -- & -- & -- & --\\
4 & 3 & 1 & -- & -- & 1 & -- & --\\
5 & 3 & 3 & -- & -- & 1 & -- & --\\
6 & 4 & 3 & 1 & -- & 2 & 1 & --\\
7 & 4 & 5 & 1 & -- & 2 & 1 & --\\
8 & 5 & 6 & 2 & -- & 4 & 2 & 1\\
9 & 4 & 10 & 2 & -- & 4 & 2 & 1\\
10 & 4 & 8 & 4 & -- & 5 & 2 & 1\\
11 & 3 & 9 & 2 & -- & 3 & 1 & --\\
12 & 3 & 5 & 2 & 1 & 3 & 1 & --\\
13 & 2 & 4 & 1 & -- & 1 & -- & --\\
14 & 2 & 1 & 1 & -- & 1 & -- & --\\
15 & 1 & 1 & -- & -- & -- & -- & --\\
16 & 1 & -- & -- & -- & -- & -- & --\\
\bottomrule\end{tabular}\end{table}

\section{Configuration spaces and classifying spaces}\label{sec:configuration}

\subsection{The smooth configuration space and the quotient stack}

Write
\[
F_d(\mathbb{P}^n)=(\mathbb{P}^n)^d-\bigcup_{a<b}\Delta_{ab},
\quad U_{n,d}=F_d(\mathbb{P}^n)/\mathfrak{S}_d,
\quad \mathcal{Y}_{n,d}=[(\mathbb{P}^n)^d/\mathfrak{S}_d].
\]
Here \(\Delta_{ab}\) is the diagonal on which the \(a\)-th and \(b\)-th points coincide.
We use the stack notation for equivariant Chow groups,
defined by mixed-space approximations \cite[Section~2.2]{eg},
and for Borel equivariant cohomology \cite[Section~2.8]{eg}.
On the free configuration open set the equivariant Chow groups
agree with the Chow groups of \(U_{n,d}\) by \cite[Proposition~8(a)]{eg}.
The map from the Borel construction to \(U_{n,d}\) is a bundle with contractible fiber \(E\mathfrak{S}_d\),
so it induces the integral cohomology comparison.

The collision locus has complex codimension \(n\).
For \(0\leq c<n\) and \(d\geq2\),
the localization formulas for Chow groups give
\begin{equation}
\label{eq:coarsecomparison}
\operatorname{CH}_{nd-c}(X_{n,d})
\cong \operatorname{CH}^c(U_{n,d})
\cong \operatorname{CH}^c(\mathcal{Y}_{n,d}).
\end{equation}
For \(2c\leq2n-2\), the compatible topological comparison is
\begin{equation*}
H_{2nd-2c}(X_{n,d};\mathbb{Z})
\cong H^{2c}(U_{n,d};\mathbb{Z})
\cong H^{2c}(\mathcal{Y}_{n,d};\mathbb{Z}).
\end{equation*}
The first isomorphism follows from Borel--Moore localization
and Poincar\'e duality on the smooth open set.
For the second,
removing the collision strata in a mixed-space approximation preserves cohomology in degrees at most \(2n-2\),
by the Thom isomorphism on successive smooth strata.
The action on \((\mathbb{P}^n)^d\) is linearized by \(\mathcal{O}(1,\ldots,1)\),
so equivariant Chow localization applies \cite[Proposition~5]{eg}.

Let \(G_d=\mathbb{G}_m^d\rtimes\mathfrak{S}_d\),
where \(\mathbb{G}_m\) is the multiplicative group and \(\mathfrak{S}_d\) permutes the \(d\) factors.
We denote the classifying stack of a group \(G\) by \(BG\)
and take its cohomology on the corresponding topological classifying space.
Its representation \((\mathbb{A}^{n+1})^d\) has an open subset \((\mathbb{A}^{n+1}-0)^d\)
with quotient stack \(\mathcal{Y}_{n,d}\).
On mixed spaces over a free approximation to \(BG_d\),
the full representation gives a vector bundle
and the complement of the indicated open has codimension \(n+1\).
Equivariant homotopy invariance and localization \cite[Section~2.2, Lemma~1 and Proposition~5]{eg} give the Chow comparison.
In the Borel fibration over \(BG_d\) the fiber \((\mathbb{C}^{n+1}\setminus\{0\})^d\) has the homotopy type of \((S^{2n+1})^d\).
The Serre spectral sequence gives the cohomology comparison in degrees at most \(2n\):
\[
\operatorname{CH}^c(\mathcal{Y}_{n,d})\cong\operatorname{CH}^c(BG_d)
\quad(c\leq n),\quad
H^k(\mathcal{Y}_{n,d};\mathbb{Z})\cong H^k(BG_d;\mathbb{Z})
\quad(k\leq2n).
\]

\subsection{A degree-two calculation for the torus wreath product}

\begin{proposition}
For \(d\geq2\) there are compatible additive decompositions
\begin{align}
\operatorname{CH}^1(BG_d)
&\cong\mathbb{Z}\oplus\operatorname{CH}^1(B\mathfrak{S}_d),
\label{eq:wreathone}\\
\operatorname{CH}^2(BG_d)
&\cong\mathbb{Z}^2\oplus\operatorname{CH}^2(B\mathfrak{S}_d)
\oplus\operatorname{CH}^1(B\mathfrak{S}_{d-1}),\label{eq:wreathch}\\
H^4(BG_d;\mathbb{Z})
&\cong\mathbb{Z}^2\oplus H^4(B\mathfrak{S}_d;\mathbb{Z})
\oplus H^2(B\mathfrak{S}_{d-1};\mathbb{Z}).\label{eq:wreathh}
\end{align}
In codimension two the cycle class map is the identity on the displayed free summand,
the usual cycle class map on \(B\mathfrak{S}_d\),
and the first Chern class isomorphism on the last summand.
The free rank-one term in Chow codimension one is generated by the hyperplane incidence,
and its restriction to the ordered cover has class \(\sum_{j=1}^d h_j\),
where \(h_j\) is the pullback of the hyperplane class \(h=c_1(\mathcal{O}_{\mathbb{P}^n}(1))\) from the \(j\)-th factor.
\end{proposition}

\begin{proof}
Use \(\mathcal{Y}=\mathcal{Y}_{n,d}\) with \(n\geq2\).
Fix a hyperplane \(H\subset\mathbb{P}^n\).
The open stack \(\mathcal{O}=[(\mathbb{A}^n)^d/\mathfrak{S}_d]\) is a vector bundle over \(B\mathfrak{S}_d\).
Under the vector bundle isomorphism for the Chow groups of \(\mathcal{O}\),
pullback by the projection \(\pi:\mathcal{Y}\rightarrow B\mathfrak{S}_d\) is a section of restriction to \(\mathcal{O}\).
Stratify the boundary by the number of coordinates in \(H\).
The stratum with exactly one such coordinate is
\[
H\times[(\mathbb{A}^n)^{d-1}/\mathfrak{S}_{d-1}].
\]
Its codimension-one Chow group is \(\mathbb{Z} h\oplus\operatorname{CH}^1(B\mathfrak{S}_{d-1})\).
The locus with at least two coordinates in \(H\) has a single irreducible component in codimension two.
Localization therefore gives generators for \(\operatorname{CH}^2(\mathcal{Y})\)
consisting of \(\pi^*\operatorname{CH}^2(B\mathfrak{S}_d)\)
and the following three incidence classes.
Here \(\operatorname{sgn}_r\) denotes the sign character of \(\mathfrak{S}_r\)
and also its associated line bundle.
\[
\begin{array}{c|l}
\beta_2&
[\mathbb{P}^{n-2}\times(\mathbb{P}^n)^{d-1}/\mathfrak{S}_{d-1}]
\text{ pushed to }\mathcal{Y},\\
\beta_{11}&
[H^2\times(\mathbb{P}^n)^{d-2}/
(\mathfrak{S}_2\times\mathfrak{S}_{d-2})]
\text{ pushed to }\mathcal{Y},\\
\tau&
c_1(\operatorname{sgn}_{d-1})\text{ on }
[H\times(\mathbb{P}^n)^{d-1}/\mathfrak{S}_{d-1}]
\text{ pushed to }\mathcal{Y}.
\end{array}
\]
The first two pull back to
\[
m_2=\sum_{j=1}^d h_j^2,\quad
e_2=\sum_{a<b}h_ah_b
\]
on \((\mathbb{P}^n)^d\).
They are independent integral classes,
and the torsion generators restrict to zero.
Thus \(\beta_2,\beta_{11}\) freely generate a copy of \(\mathbb{Z}^2\),
with no relation involving torsion.

For \(d=2\), \(\tau=0\). For \(d\geq3\), \(2\tau=0\).
To see that it is nonzero, choose a point \(o\in\mathbb{P}^n-H\)
and use the map
\[
\mathbb{P}^n\times B\mathfrak{S}_{d-1}\longrightarrow\mathcal{Y}
\]
which varies the first coordinate and sets the remaining coordinates equal to \(o\).
Pullback of \(\tau\) is
\[
h\,c_1(\operatorname{sgn}_{d-1}),
\]
which is nonzero by the projective bundle formula
and \(\operatorname{CH}^1(B\mathfrak{S}_{d-1})=\mathbb{Z}/2\),
via the character group identification in \cite[Theorem~1]{eg}.
Only the first-coordinate incidence contributes,
since the other coordinates lie outside \(H\).
Finally, \(\tau\) restricts to zero on \(\mathcal{O}\),
whereas the base summand restricts isomorphically.
These observations establish \eqref{eq:wreathch},
including all additive extensions.
The same boundary argument in codimension one proves \eqref{eq:wreathone}.

For cohomology use
\[
B\mathbb{G}_m^d\longrightarrow BG_d\longrightarrow B\mathfrak{S}_d.
\]
The Serre spectral sequence in total degree four has terms
\[
H^4(B\mathfrak{S}_d;\mathbb{Z}),\quad
H^2(\mathfrak{S}_d;\mathbb{Z}^d)
\cong H^2(B\mathfrak{S}_{d-1};\mathbb{Z}),\quad
\mathbb{Z}m_2\oplus\mathbb{Z}e_2.
\]
Shapiro's isomorphism here restricts to the subgroup \(\mathfrak{S}_{d-1}\)
fixing the first coordinate
and projects the permutation module to that coordinate.
The section to the fibration splits the base term.
The cycle classes of \(\beta_2,\beta_{11}\) lift the two invariant polynomial classes.
The class of \(\tau\) lies in filtration at least two because it is torsion
and the fiber has torsion free cohomology concentrated in even degrees.
The restriction to \(\mathbb{P}^n\times B\mathfrak{S}_{d-1}\) computed above
induces the Shapiro isomorphism on the \((2,2)\) term, by naturality of the Serre filtration.
Its component there is \(h\,c_1(\operatorname{sgn}_{d-1})\),
which generates that term for \(d\geq3\).
For \(d=2\) the term is zero.
Thus all these terms survive;
the same explicit classes and restrictions split the additive extensions.
This proves \eqref{eq:wreathh}
and its compatibility with the cycle class map.
\end{proof}

\subsection{The symmetric group in degree four}

The \(H^4\) column below is Boyd's type-\(A_{d-1}\) calculation
of \(H_3(\mathfrak{S}_d;\mathbb{Z})\) \cite[Appendix, Table~1]{boyd}
via the integral universal coefficient theorem,
since the homology of a finite group is finite in positive degrees.
For the Chow column, take \(n=3\) in \eqref{eq:coarsecomparison}.
In \eqref{eq:wreathch} the summand indexed by \(\mathfrak{S}_{d-1}\) is zero for \(d=2\)
and has order two for \(d\geq3\),
generated by the first Chern class of the sign character \cite[Theorem~1]{eg}.
Comparing with Theorem~\ref{thm:intro-low} gives the Chow column.
\[
\begin{array}{c|c|c}
d&\operatorname{CH}^2(B\mathfrak{S}_d)&H^4(B\mathfrak{S}_d;\mathbb{Z})\\
\hline
0,1&0&0\\
2&\mathbb{Z}/2&\mathbb{Z}/2\\
3&\mathbb{Z}/6&\mathbb{Z}/6\\
4,5&\mathbb{Z}/12\oplus\mathbb{Z}/2&\mathbb{Z}/12\oplus\mathbb{Z}/2\\
\geq6&\mathbb{Z}/12\oplus\mathbb{Z}/2&\mathbb{Z}/12\oplus(\mathbb{Z}/2)^2 .
\end{array}
\]
Totaro describes the Chow ring of \(B\mathfrak{S}_d\)
using complex cobordism
and gives the additive split injection to integral cohomology \cite[Section~10 and Theorem~11.1]{totaro}.
The two columns give a zero cokernel through \(d=5\)
and a cokernel \(\mathbb{Z}/2\) for \(d\geq6\).

\subsection{The boundary case of the projective plane}

For \(n=2\), the collision boundary has codimension two,
so \eqref{eq:coarsecomparison} does not apply in that codimension.
We first compare cycle class cokernels by two localization arguments.
Write \(X=X_{2,d}\), \(N=2d\), \(U=U_{2,d}\),
and \(\mathcal{Y}=\mathcal{Y}_{2,d}\).
Let \(B=X\setminus U\) and \(\mathcal{D}=\mathcal{Y}\setminus U\).

\begin{lemma}
For \(d\geq2\), restriction to \(U\) induces isomorphisms
\begin{align*}
\operatorname{coker}\bigl(
\operatorname{CH}_{N-2}(X)\longrightarrow H_{2N-4}(X;\mathbb{Z})
\bigr)
&\cong
\operatorname{coker}\bigl(
\operatorname{CH}^2(U)\longrightarrow H^4(U;\mathbb{Z})\bigr)\\
&\cong
\operatorname{coker}\bigl(
\operatorname{CH}^2(\mathcal{Y})\longrightarrow
H^4(\mathcal{Y};\mathbb{Z})\bigr).
\end{align*}
\end{lemma}

\begin{proof}
The coarse boundary \(B\) is irreducible of dimension \(N-2\).
Let \(B^\circ\) consist of cycles with exactly one double point and \(d-2\) distinct single points,
all different from the double point.
Its complement has dimension at most \(N-4\).
Moreover,
\[
B^\circ\cong F_{d-1}(\mathbb{P}^2)/\mathfrak{S}_{d-2},
\]
where the distinguished first point is the double point.
The Fadell--Neuwirth fibration that forgets the last point \cite[Theorem~3]{fadell-neuwirth}
implies by induction that the ordered space \(F_{d-1}(\mathbb{P}^2)\) is simply connected,
since \(\mathbb{P}^2\) and its complements of finite sets of points are simply connected.
Thus \(\pi_1(B^\circ)=\mathfrak{S}_{d-2}\) is finite.
Borel--Moore localization and duality on \(B^\circ\) give
\[
H_{2N-5}(B;\mathbb{Z})
\cong H^{\mathrm{BM}}_{2N-5}(B^\circ;\mathbb{Z})
\cong H^1(B^\circ;\mathbb{Z})=0.
\]
The top cycle class map \(\operatorname{CH}_{N-2}(B)\rightarrow H_{2N-4}(B;\mathbb{Z})\)
is the isomorphism \(\mathbb{Z}\rightarrow\mathbb{Z}\)
on fundamental classes \cite[Lemma~19.1.1--19.1.2]{fulton}.
Chow localization and Borel--Moore localization therefore
give the compatible right exact rows
\[
\begin{array}{ccccc}
\operatorname{CH}_{N-2}(B)&\longrightarrow&
\operatorname{CH}_{N-2}(X)&\longrightarrow&
\operatorname{CH}^2(U)\longrightarrow0\\
\downarrow\wr&&\downarrow&&\downarrow\\
H_{2N-4}(B;\mathbb{Z})&\longrightarrow&
H_{2N-4}(X;\mathbb{Z})&\longrightarrow&
H^4(U;\mathbb{Z})\longrightarrow0.
\end{array}
\]
Their cokernels agree by a diagram chase.

For the stack comparison, delete the strata with a triple point or two double points.
They have complex codimension at least four in \(\mathcal{Y}\),
so their removal changes neither \(\operatorname{CH}^2\) nor \(H^4\).
The remaining boundary is a smooth regular substack of codimension two,
namely,
\[
\mathcal{D}^\circ\cong
B\mathfrak{S}_2\times
\bigl(F_{d-1}(\mathbb{P}^2)/\mathfrak{S}_{d-2}\bigr).
\]
The first factor acts trivially along the diagonal.
Its action on the normal bundle preserves the complex orientation.
The preceding fundamental group argument implies
\[
H^0(\mathcal{D}^\circ;\mathbb{Z})=\mathbb{Z},
\quad H^1(\mathcal{D}^\circ;\mathbb{Z})=0.
\]
Consequently equivariant Chow localization
and the integral Thom--Gysin sequence give
\[
\begin{array}{ccccc}
\mathbb{Z}&\longrightarrow&\operatorname{CH}^2(\mathcal{Y})
&\longrightarrow&\operatorname{CH}^2(U)\longrightarrow0\\
\big\Vert&&\downarrow&&\downarrow\\
\mathbb{Z}&\longrightarrow&H^4(\mathcal{Y};\mathbb{Z})
&\longrightarrow&H^4(U;\mathbb{Z})\longrightarrow0.
\end{array}
\]
The left vertical map identifies the fundamental algebraic cycle
with the integral Thom class.
The second cokernel comparison follows.
These equivariant statements may all be made on mixed spaces as in \cite[Proposition~5 and 8(a)]{eg}.
\end{proof}

By Theorem~\ref{thm:intro-low},
both cokernels on the open configuration space
and the quotient stack in the plane case are zero for \(2\leq d\leq5\)
and cyclic of order two for \(d\geq6\).

\section{Integral presentations and cellular calculations}\label{sec:effective}

The present section provides a separate calculation of integral matrices
whose columns include the fundamental chains of algebraic cycles.
We use \(\operatorname{Cyc}_p(V)=V^p/C_p\),
where \(C_p\) is the cyclic group of prime order \(p\),
acting by cyclic permutation of the factors.

\subsection{Generators from cyclic products}

Let \(A=\bigoplus_{\lambda}(\mathbb{Z}/a_\lambda)e_\lambda\)
be a finitely generated graded group written in elementary divisors,
with cycle dimension \(m_\lambda=\deg e_\lambda\) and with \(a_\lambda=0\) for a free generator.
Define
\[
 I_p=\{\lambda:m_\lambda>0,\
       a_\lambda=0\text{ or }a_\lambda\text{ is a power of }p\}.
\]
The additive form of Totaro's cyclic product functor \cite[Section~7 and Lemma~8.1]{totaro} has the following summands:
\begin{enumerate}
\item
For each cyclic orbit of tuples   \((\lambda_1,\ldots,\lambda_p)\),
except the constant tuple at an   index of \(I_p\),
take   \(\mathbb{Z}/\gcd(a_{\lambda_1},\ldots,a_{\lambda_p})\) in dimension   \(\sum_i m_{\lambda_i}\).
\item
For \(\lambda\in I_p\), take \(\mathbb{Z}/(p a_\lambda)\)   in dimension \(p m_\lambda\).
\item
For \(\lambda\in I_p\) and \(m_\lambda<j<p m_\lambda\), take   \(\mathbb{Z}/p\) in dimension \(j\).
\end{enumerate}
We write this group as \(F_p(A)\),
with the conventions \(\gcd(0,\ldots,0)=0\) and \(\mathbb{Z}/1=0\).
The respective generators are cyclic orbit products, cyclic powers \(\gamma_m\),
and Totaro's operations \(\alpha_m^j\).
If \(V\) has a finite stratification whose strata are isomorphic to Zariski open subsets of affine spaces
and the integral cycle class map \(\operatorname{CH}_*(V)\rightarrow H_*^{\mathrm{BM}}(V;\mathbb{Z})\) is split injective,
then \(F_p(\operatorname{CH}_*(V))\cong\operatorname{CH}_*(\operatorname{Cyc}_p(V)).\)
The cyclic product has the same properties.
For products of such varieties the Chow cross product identifies the Chow groups
with the ordinary integral tensor product \cite[Lemma~6.2 and 8.1]{totaro}.
For the resulting closure properties in the projective case, see \cite[Lemma~3.2]{ch}.

For \(d=\sum_{r\geq0}b_rp^r\) in base \(p\),
choose a Sylow \(p\)-subgroup \(P\subset\mathfrak{S}_d\)
as the product of the iterated cyclic wreath products on \(b_r\) blocks of size \(p^r\).
Define \(V_{p,0}=\mathbb{P}^n\)  and \(V_{p,r+1}=\operatorname{Cyc}_p(V_{p,r})\).
The quotient \(Y_p=(\mathbb{P}^n)^d/P\) is \(\prod_r V_{p,r}^{b_r}\).
Starting with the classes of linear subspaces in \(\mathbb{P}^n\),
iterate \(F_p\) and the Chow cross product to obtain generators on \(Y_p\).
Representatives may be kept at each step.
For an integral subvariety \(Z\) of dimension \(m\), the cyclic power is represented by \(Z^p/C_p\).
On the complement of the diagonal in \(Z^p/C_p\) the cyclic cover gives the line bundle \(L\)
associated with a fixed faithful character of \(C_p\).
If \(\Delta Z\subset Z^p\) denotes the small diagonal,
then \(\alpha_m^j([Z])\) is represented there by
\[
 c_1(L)^{pm-j}\cap[(Z^p-\Delta Z)/C_p].
\]
Compute this intersection by successive Cartier divisors and take closures.
Localization gives a unique class in dimension \(j>m\),
since the diagonal has dimension \(m\).
The addition law for \(\gamma_m\) and additivity of \(\alpha_m^j\) handle signed representatives \cite[Section~7]{totaro}.
Cyclic orbit products and the ordinary cross products use the corresponding proper pushforwards.
All these cycles can be constructed over algebraic numbers.

For each prime \(p\leq d\), push the resulting cycles to \(X_{n,d}\) by \(f_p\colon Y_p\rightarrow X_{n,d}\),
with their generic degrees.
The union \(\Gamma_q\) of the resulting \(q\)-cycles generates \(\operatorname{CH}_q(X_{n,d})\)
over \(\mathbb{Z}\) when \(d\geq2\).
Indeed, the coarse quotient transfers satisfy
\((f_p)_*\operatorname{tr}_{P}^{\mathfrak{S}_d}
=[\mathfrak{S}_d:P]\operatorname{id}\)
\cite[Proposition~2.2]{ch}.
The Sylow indices are relatively prime,
so the transfer identities give integral generation as in \cite[proofs of Proposition~3.1 and Theorem~3.3]{ch}.

\subsection{Relations and Smith normal form}

\begin{proof}[Proof of Theorem~\ref{thm:intro-presentation}]

For \(d\geq2\), enlarge the generating family \(\Gamma_q\)
to include the individual irreducible \(q\)-dimensional components of its cycle supports
and use those components as generators.
For background on computing Betti numbers by global triangulation, see \cite[Section~1, P.~98]{basu}.
A projective embedding and the Hermitian projector model of complex projective space realize \(X_{n,d}(\mathbb{C})\)
and the finitely many closed supports as compact semialgebraic sets.
Their defining formulas use a common finite family of polynomials over the real algebraic numbers.
Basu's compatible triangulation construction \cite[Theorem~4.5]{basu-triangulation}
computes a triangulation compatible with all the closed supports.
Each closed support becomes a subcomplex.

For each irreducible support \(L\) of dimension \(q\),
the top homology \(H_{2q}(L;\mathbb{Z})\) is infinite cyclic with the complex fundamental class
as a generator \cite[Lemma~19.1.1--19.1.2]{fulton}.
In its subcomplex there are no chains above degree \(2q\),
so an integral basis of the top boundary kernel gives its fundamental chain up to sign.
Either sign generates the same subgroup.
Write \((C_\bullet,\partial)\) for the integral simplicial chain complex of the chosen triangulation.
Let \(Z\) be the matrix whose columns are these fundamental chains in \(C_{2q}\).
Let \(B=\operatorname{im}\partial_{2q+1}\), \(K=\ker\partial_{2q}\), and \(\Lambda=B+\operatorname{im}Z\).
The inclusions \(B\subseteq\Lambda\subseteq K\) give
\[
  \operatorname{CH}_q(X_{n,d})\cong \Lambda/B,\quad
  D_q(n,d)\cong K/\Lambda.
\]
The first identification uses generation
and the injectivity of the cycle class map \cite[Theorem~1.1]{ch}.
The second follows by taking its cokernel.

Let \(T_\Lambda\) and \(T_K\) be matrices whose columns form integral bases of \(\Lambda\) and \(K\),
obtained from Hermite or Smith normal form.
The coordinate matrices \(E\) and \(F\) defined by \(\partial_{2q+1}=T_\Lambda E\)
and \(T_\Lambda=T_K F\) give \(\operatorname{coker}E\cong\Lambda/B\)
and \(\operatorname{coker}F\cong K/\Lambda\).
If a presentation matrix has rank \(s\)
and the greatest common divisor of its \(j\times j\) minors is \(\delta_j\) with \(\delta_0=1\),
its nonzero Smith entries are \(\delta_j/\delta_{j-1}\) for \(1\leq j\leq s\).
An entry \(\sigma\) gives one \(\mathbb{Z}/p^{v_p(\sigma)}\) for each prime with \(v_p(\sigma)>0\).
The Chow presentation uses the generated lattice \(\Lambda\) with its full integral index.
For \(d=0\) use the point as generator in dimension zero.
For \(d=1\) and \(0\leq q\leq n\), take a linear \(\mathbb{P}^q\subseteq\mathbb{P}^n\) and a triangulation compatible with it.
In dimensions above that of the variety take the empty family.
These choices give the claimed presentations.
\end{proof}

\subsection{Cellular verification}
The coefficients in Theorem~\ref{thm:bar-formula}
can be computed by truncating the geometric series at the prescribed weight.
We also checked the bar calculation using the closures
in Proposition~\ref{prop:prefix-generators} directly as integral cellular cycles.
We describe the second calculation here,
in order to specify precisely what the numerical comparison tests.

In an affine summand \(\operatorname{SP}^m(\mathbb{A}^j)\),
write \(H=2j\)  for the real dimension of \(\mathbb{A}^j\).
For this calculation one starts with \(S^1=[-1,1]/\{-1,1\}\).
In \(\operatorname{SP}^{\infty} (S^1)\),
the cell for \(r\) ordered support points with prescribed positive multiplicities
has the closed sorting simplex \(-1\leq u_1\leq\cdots\leq u_r\leq1\) as characteristic domain.
A collision merges multiplicities, and an endpoint deletes its multiplicity at the base point.
These give the attaching maps in lower dimensions.
The filtration by weight is by subcomplexes,
and addition has weight equal to the sum of weights and at most the sum of the support sizes.
This gives the normal filtration and cellular multiplication with one zero-cell required
by Milgram \cite[Theorem~3.4]{mil}.
Iterating the theorem \(H-1\) times gives the decomposition ordered by all \(H\) real coordinates.
In the exact weight complex,
a cell is described by lexicographically ordered points
and the common prefix lengths \(c_1,\ldots,c_{m-1}\in\{0,\ldots,H\}\) of consecutive points.
Equality \(c_i=H\) allows coincident points.
The cell dimension is \(Hm-\sum c_i\).
This model may be obtained directly by ordering the first real coordinates,
then ordering the second coordinates within each tie,
and continuing to the last coordinate.
Orient each cell by its free real coordinates in preorder of the resulting ordered tree.
The compactification point gives the relative base point.

A finite boundary face occurs when two adjacent child coordinates tie.
Identify the right child's coordinate with the left one's
and interleave the two lists of next level children in every order preserving the separate lists.
At a terminal tie the two multiplicities add.
If the right coordinate has zero-based preorder index \(i\),
the coefficient for a shuffle is \((-1)^{i+1}\) times the sign of the permutation of the surviving free coordinates.
Indeed the outward transverse vector can be chosen to be minus the right coordinate vector.
The shuffles enumerate the sheets over a generic point of the face.
Sum their degrees whenever they yield the same target cell.
For an algebraic prefix tree its top cells have all \(c_i\) even,
and are exactly the distinct planar orderings of the tree.
Each receives coefficient \(+1\) since preorder lists real and imaginary coordinates in consecutive complex oriented pairs.

Let \(B\) be the matrix of the cellular differential in degree \(2q+1\)
and let \(Z\) have these reduced cycles as columns in degree \(2q\).
For a prime \(p\) and \(a\geq1\),
define
\[
 b_a=\log_p|\operatorname{im}([B\mid Z]\bmod p^a)|
      -\log_p|\operatorname{im}(B\bmod p^a)|,\quad b_0=0 .
\]
For \(a\geq1\) the multiplicity of the cyclic summand of order \(p^a\)
in the Chow group is \(2b_a-b_{a-1}-b_{a+1}\).
In fact the cycle image splits in homology by \cite{ch} together with the motivic direct sum,
and homology splits in the quotient of the chain group by boundaries
since the next boundary image is free.
Reduction modulo \(p^a\) therefore measures the order of the Chow group modulo \(p^a\).
A cyclic summand of order \(p^v\) contributes \(\min(a,v)\) to \(b_a\),
while the free rank contributes linearly.

\Needspace{6\baselineskip}
The two computations agreed in every dimension \(0\leq q\leq jm\) for \(j=2,\ 1\leq m\leq8\), for \(j=3,\ 1\leq m\leq7\),
and for \(j=4,\ 1\leq m\leq6\), giving 261 comparisons of affine groups.
For the projective plane the remaining affine factor is \(\operatorname{SP}^k(\mathbb{A}^1)\cong\mathbb{A}^k\),
so these checks cover every entry in Table~\ref{tab:plane}.
The chain comparison in Section~\ref{sec:double-bar}
proves the formula in all dimensions and symmetric degrees.

\end{document}